\documentclass[12pt]{amsart}
\usepackage{amsmath,amsthm,amsfonts,amssymb,mathrsfs}
\usepackage[all]{xy}                     
\UseTips                                        
\newdir^{ (}{{}*!/-3pt/\dir^{(}}
\newdir_{ (}{{}*!/-3pt/\dir_{(}}

\RequirePackage[dvipsnames,usenames]{color}  

\usepackage[total={6.5in,8.75in}, top=1.2in, left=1.0in, includefoot]{geometry}
\usepackage{amssymb}
\usepackage{latexsym}
\usepackage{amsmath,amsthm}
\usepackage{aeguill}
\usepackage{amssymb}
\usepackage{mathrsfs}
\usepackage{hyperref}
\usepackage{etoolbox}
\usepackage{enumerate}
\usepackage{bbold}
\usepackage{wasysym}
\usepackage[OT1]{fontenc}
\usepackage[dvipsnames]{xcolor}
\usepackage{graphicx} 

\usepackage{tikz}[2013/12/13]
\usetikzlibrary{positioning}

\usetikzlibrary{shapes.geometric}
\usepackage{bm} 

\makeatletter
\pretocmd{\chapter}{\addtocontents{toc}{\protect\addvspace{15\p@}}}{}{}
\pretocmd{\section}{\addtocontents{toc}{\protect\addvspace{3\p@}}}{}{}
\makeatother

\makeatletter
\def\@tocline#1#2#3#4#5#6#7{\relax
  \ifnum #1>\c@tocdepth 
  \else
    \par \addpenalty\@secpenalty\addvspace{#2}%
    \begingroup \hyphenpenalty\@M
    \@ifempty{#4}{%
      \@tempdima\csname r@tocindent\number#1\endcsname\relax
    }{%
      \@tempdima#4\relax
    }%
    \parindent\z@ \leftskip#3\relax \advance\leftskip\@tempdima\relax
    \rightskip\@pnumwidth plus4em \parfillskip-\@pnumwidth
    #5\leavevmode\hskip-\@tempdima
      \ifcase #1
       \or\or \hskip .5em \or \hskip 1em \else \hskip 1.5em \fi%
      #6\nobreak\relax
    \dotfill\hbox to\@pnumwidth{\@tocpagenum{#7}}\par
    \nobreak
    \endgroup
  \fi}
\makeatother
\DeclareSymbolFont{bbold}{U}{bbold}{m}{n}
\DeclareSymbolFontAlphabet{\mathbbold}{bbold}

\newcommand{\C}{\mathbb{C}}
\newcommand{\N}{\mathbb{N}}
\newcommand{\Z}{\mathbb{Z}}
\newcommand{\R}{\mathbb{R}}
\newcommand{\Q}{\mathbb{Q}}
\newcommand{\F}{\mathbb{F}}
\newcommand{\A}{\mathbb{A}}
\newcommand{\G}{\mathbb{G}}

\newcommand{\Gal}{\operatorname{Gal}}

\renewcommand{\ss}{\operatorname{ss}}
\newcommand{\der}{\operatorname{der}}

\newcommand{\End}{\operatorname{End}}

\newcommand{\SO}{\mathrm{SO}}

\newcommand{\GL}{\mathrm{GL}}
\newcommand{\PGL}{\mathrm{PGL}}
\newcommand{\SL}{\mathrm{SL}}

\newcommand{\Sp}{\mathrm{Sp}}

\newcommand{\GO}{\mathrm{GO}}

\def\bG{\mathbf{G}}
\def\bH{\mathbf{H}}
\def\bS{\mathbf{S}}

\def\bT{\mathbf{T}}

\def\Lieg{\mathfrak{g}}
\def\Liet{\mathfrak{t}}

\def\bpx{\begin{pmatrix}}
\def\epx{\end{pmatrix}}

\newcommand\Hex{\textbf{\Large\hexagon}}

\newcommand{\hto}{\hookrightarrow}
\newcommand{\tr}{\mathbb{1}}
\newcommand{\St}{\mathrm{Std}}

\theoremstyle{definition}

\newtheorem{thm}{Theorem}[section]

\newtheorem{cor}[thm]{Corollary}

\newtheorem{prop}[thm]{Proposition}
\newtheorem{lemma}[thm]{Lemma}

\newtheorem{remark}[thm]{Remark}

\newtheorem{defi}[thm]{Definition}

\advance\textheight by .07cm

\title[]{Determining representations from  type A irreducible formal characters}

\author{Chun-Yin Hui}
\address{Department of
 Mathematics, The University of Hong
 Kong, Pokfulam, Hong Kong}
\email{chhui@maths.hku.hk, pslnfq@gmail.com}

\author{Jun Yu}
\address{School of Mathematical Sciences and Beijing International Center for
Mathematical Research, Peking University, No. 5 Yiheyuan Road, Beijing
100871, China.}
\email{junyu@bicmr.pku.edu.cn}


\thanks{}

\begin{document}
\maketitle

\begin{center}
\textit{In memory of Yuri G. Zarhin}
\end{center}

\begin{abstract}
Let $\bG\subset\GL_{n,\C}$ be a connected, type $A$ semisimple subgroup that acts irreducibly on the ambient space.
We completely determine the connected semisimple subgroups $\bH\subset\GL_{n,\C}$ whose formal characters are the same as 
that of $\bG$. This classification result is then applied to establish new $\lambda$-independence results 
for the algebraic monodromy groups $\bG_\lambda$ of 
certain compatible system of $\lambda$-adic Galois representations.
\end{abstract}

{\tableofcontents}

\newpage
\section{Introduction}\label{1}
\subsection{Determining representations from formal characters}\label{1.1}
\subsubsection{}\label{1.1.1}
Let  $\rho:\bG\to\GL_{n,\C}$ be a faithful representation of a connected semisimple complex algebraic group $\bG$ and 
let $\bT$ be a maximal torus of $\bG$. The question \textbf{Q1}
below is of particular interest; it is first considered in \cite[$\mathsection4$]{LP90} assuming that $\rho$ is irreducible. 
We shall see its relation to the $\lambda$-independence of 
the algebraic monodromy groups $\bG_\lambda\subset\GL_{n,\overline E_\lambda}$
of a compatible system in $\mathsection1.2$.\medskip

\noindent \textbf{Q1.} To what extent is the faithful representation $\rho:\bG\to\GL_{n,\C}$ determined by 
the restriction of $\rho$ to $\bT$ (i.e., the \emph{formal character})?\medskip

To elaborate the question, we need to put an equivalence relation on the faithful representations of algebraic groups.

\begin{defi}\label{weakeq}
Given two faithful representations  of complex linear algebraic groups  $\rho_i:\bG_i\to\GL_{n,\C}$ where $i=1,2$,
we say that they are weakly equivalent (denoted $\rho_1\approx \rho_2$) 
if there is an isomorphism $i:\bG_1\to \bG_2$ such that 
$\rho_2\circ i\simeq \rho_1$ as equivalent representations of $\bG_1$.
\end{defi}

\noindent It follows that $\rho_1\approx\rho_2$ is equivalent to the image subgroups $\rho_1(\bG_1)$ and $\rho_2(\bG_2)$
being conjugate in $\GL_{n,\C}$. In particular, $\rho_1\circ\alpha\approx \rho_1$ 
for any automorphism $\alpha$ of $\bG_1$.
If $\bT_i$ is a maximal torus of $\bG_i$ for $i=1,2$, 
let $\Lambda_i:=\mathrm{Hom}(\bT_i,\C^\times)$ be the weight lattice of $\bT_i$.
The formal character $\rho_i|_{\bT_i}$ corresponds to a multiset of weights $\Xi_i\subset\Lambda_i$. 
We say that $\rho_1$ and $\rho_2$ have 
\emph{the same formal character} if $\rho_1|_{\bT_1}\approx\rho_2|_{\bT_2}$, 
or equivalently, the subtori $\rho_1(\bT_1)$ and $\rho_2(\bT_2)$
are conjugate in $\GL_{n,\C}$.
This is also equivalent to the existence of 
a group isomorphism $\Lambda_1\simeq \Lambda_2$ that corresponds the two multisets $\Xi_1$ and $\Xi_2$.
Such a definition is independent of the choices of maximal tori.
Next, the formal character of a subgroup $\bG\subset\GL_{n,\C}$ is defined as the 
conjugacy class in $\GL_{n,\C}$ of a maximal torus $\bT$ of $\bG$.
Since weak equivalence depends only on the images
of the faithful representations, it is useful to reformulate $\textbf{Q1}$ as follows.\medskip

\noindent \textbf{Q1'.} Let $\bG$ and $\bH$ be connected semisimple subgroups of $\GL_{n,\C}$ that 
have the same formal character (i.e., their maximal tori are conjugate in $\GL_{n,\C}$). 
When are $\bG$ and $\bH$ conjugate in $\GL_{n,\C}$?

\subsubsection{}\label{1.1.2}
Adopt the convention 
\begin{itemize}
\item $A_m:=\mathfrak{sl}(m+1)$ for $m\geq 1$, 
\item $B_m:=\mathfrak{so}(2m+1)$ for $m\geq 1$,
\item $C_m:=\mathfrak{sp}(2m)$ for $m\geq 1$, 
\item $D_m:=\mathfrak{so}(2m)$ for $m\geq 2$,
\end{itemize}
 for classical complex Lie algebras, and $E_6$, $E_7$, $E_8$, $F_4$, $G_2$ 
for exceptional complex Lie algebras. Note the coincidence $A_1= B_1= C_1$, $B_2= C_2$, 
$D_2= A_1\times A_1$, and $D_3= A_3$.
According to the classification of Cartan-Killing, the simple complex Lie algebras up to isomorphism
are given by $\{A_m,B_{m+1},C_{m+2},D_{m+3},E_6, E_7, E_8, F_4, G_2: m\in\N\}$.
The question (\textbf{Q1} or \textbf{Q1'}) has been studied under certain assumptions.\smallskip

\begin{enumerate}[(1)]
\item When $\bG$ and $\bH$ are both irreducible on the ambient space $\C^n$, 
Larsen and Pink  solved the problem by
describing all \emph{ambiguities factors} when $\bG$ and $\bH$ are not conjugate \cite[Theorem 4]{LP90}.

\item Without the irreducibility assumption, Hui proved that the semisimple Lie algebras $\mathrm{Lie}(\bG)$  and $\mathrm{Lie}(\bH)$
have the same number of $A_m$-factors for $m\in\{6,9,10,11,...\}$ (resp. same parity of the number of $A_4$-factors) \cite{Hui13}.
Moreover, if each simple factor of $\mathrm{Lie}(\bG)$ is equal to some $A_m$ where $m\in\{6,9,10,11,...\}$
(e.g., $\mathrm{Lie}(\bG)=A_6\times A_9$),
then $\bG$ and $\bH$ are conjugate in $\GL_{n,\C}$ \cite{Hui18}.

\item When $\bG$ is of type $A_1$ (i.e., $\mathrm{Lie}(\bG)\simeq A_1\times\cdots\times A_1$) and irreducible on $\C^n$,
Hui and Lee have solved the problem recently by classifying all faithful
\emph{rectangular representations} \cite{HL26}
(see Definition \ref{rectdef} and Theorem \ref{class}).
Here, the two assumptions on $\bG$ imply that the set of weights $\Xi$ is in a \emph{rectangular shape}.
A consequence of the classification result is that if the representation of $\bG$
is given by $(A_1^t, \bigotimes_{j=1}^t S^{r_j}(\mathrm{Std}))$ such that 
$r_j$ is odd for all $j$ and there is at most one $r_j=1$, then $\bG$ and $\bH$ are conjugate in $\GL_{n,\C}$.
\end{enumerate}

\noindent The relevance of the type $A$ conditions in results (2) and (3) is due to the following facts.

\begin{enumerate}[(A)]
\item Every complex connected semisimple algebraic group $\bG$ contains a type $A$ semisimple subgroup 
$\bH$ (i.e., every simple factor of $\mathrm{Lie}(\bH)$ is of type $A$) 
such that $\mathrm{rank}(\bG)=\mathrm{rank}(\bH)$, see \cite[Lemma 2.5]{Hui13}.
For instance, one has 
$$\bH=\SL_{2,\C}\times\SL_{2,\C}\subset\Sp_{4,\C}=\bG.$$
Moreover if $\bG$ is of type $A$, the type $A$ subgroup $\bH$ must be $\bG$, see \cite[Lemma 2]{HL16}.

\item[(BdS)] A consequence 
of the Borel-de Siebenthal (Double-Centralizer) Theorem \cite{BdS49}:
if $\bH\subset\bG\subset\GL_{n,\C}$ are connected reductive subgroups such that 
$\mathrm{rank}(\bG)=\mathrm{rank}(\bH)$ and
the centralizers of $\bH$ and $\bG$ in $\GL_{n,\C}$ are equal, 
then $\bG=\bH$\footnote{Learning of this crucial result through Zarhin's paper \cite{Za92}, 
Hui combined it with the Tate conjecture \cite{Fa83, FW84} to investigate Galois monodromy groups 
for abelian varieties in \cite{Hui12} and \cite{HL20}.}.
\end{enumerate}

Consider $\bG$ and $\bH$ in question \textbf{Q1'} and suppose they are not conjugate in $\GL_{n,\C}$.
When $\bG$ is of type $A$, Fact (A) implies that $\bH$ is not conjugate to a subgroup of $\bG$.
When $\bG$ is irreducible on $\C^n$, Fact (BdS) implies that $\bG$ is not conjugate to a subgroup of $\bH$.
Thus, one is curious to know
when $\bH$ is not conjugate to $\bG$ if $\bG$ is both of type $A$ and irreducible.\medskip

\noindent \textbf{Q2.} Let $\bG$ and $\bH$ be connected semisimple subgroups of $\GL_{n,\C}$ that 
have the same formal character. If $\bG$ is of type $A$ and irreducible on $\C^n$, can one determine
 $\bH$ up to conjugacy in 
$\GL_{n,\C}$?

\subsubsection{}\label{1.1.3}
A set of normal connected subgroups $\bG_1,\bG_2,...,\bG_s$ of the connected semisimple $\bG$
is said to form an \emph{almost direct product} of $\bG$ if
the natural map $\pi:\bG_1\times\bG_2\times\cdots\times\bG_s\to \bG$ is an isogeny.
In this case, we call the subgroups $\bG_1,\bG_2,...,\bG_s$ \emph{almost direct factors} of $\bG$.
If $\rho:\bG\hto\GL_{n,\C}$ is a faithful and irreducible representation,
then one obtains an external tensor decomposition 
\begin{equation}\label{td}
\rho\circ\pi=\bigotimes_{1\leq i\leq s}(\bG_i,V_i)
\end{equation}
with respect to the isogeny $\pi$ such that $(\bG_i,V_i)$ is faithful and irreducible for all $i$.
This is apparent by considering the decomposition
$\prod_{i=1}^s\mathrm{Lie}(\bG_i)\stackrel{\simeq}{\rightarrow}\mathrm{Lie}(\bG)$
and the differential $d\rho:\mathrm{Lie}(\bG)\to \End_n(\C)$. For simplicity,
we write $\rho=\bigotimes_{1\leq i\leq s}(\bG_i,V_i)$. 
Since the representations we considered are all faithful, 
we can also write $\rho$ in terms of Lie algebra representations: 
$\bigotimes_{1\leq i\leq s}(\mathrm{Lie}(\bG_i),V_i)$.
We present a complete solution to  \textbf{Q2}.\smallskip

\begin{thm}\label{main1}
Let $\bG$ and $\bH$ be connected semisimple subgroups of $\GL_{n,\C}$ that 
have the same formal character. 
Suppose $\bG$ is of type $A$ and irreducible on $\C^n$, and let $\bigotimes_{1\leq i\leq s}(\bG_i,V_i)$
be the external tensor decomposition of the tautological representation $(\bG,\C^n)$ with respect to the
almost direct factors $\bG_1,\bG_2,...,\bG_s$ of $\bG$ satisfying
\begin{enumerate}[(I)]
\item $\mathrm{Lie}(\bG_1)=A_1^{t}$ for some integer $t\geq 0$ and
\item $\mathrm{Lie}(\bG_i)=A_{m_i}$ with $m_i>1$ for all $i>1$. 
\end{enumerate}
Then the tautological representation $(\bH,\C^n)$ has an external tensor decomposition $\bigotimes_{1\leq i\leq s}(\bH_i,W_i)$
with respect to some almost direct factors $\bH_1,\bH_2,...,\bH_s$ of $\bH$ such that the following assertions hold.
\begin{enumerate}[(i)]
\item For each $1\leq i\leq s$, the faithful representations $(\bG_i,V_i)$ and $(\bH_i,W_i)$ have the same formal character.
\item If $(\bG_i,V_i)$ and $(\bH_i,W_i)$ are not weakly equivalent for some $i>1$, then 
$(\bG_i,V_i)$ is a self-dual irreducible representation of $A_2$ or $A_3$.
\item For $i=1$, if $(\bG_1, V_1)$ is given by $(A_1^t, \bigotimes_{1\leq j\leq t} S^{d_j}(\St))$
then the faithful representation $(\mathrm{Lie}(\bH_1), W_1)$ is rectangular 
with the set of lengths $\mathcal L_{W_1}=\{d_j+1:~1\leq j\leq t\}$. 
Moreover $(\bH_1, W_1)$ has an external tensor decomposition (unique up to permutation)
whose external factors belong to the following list of indecomposable hypercubic representations:
\begin{enumerate}[(a)]
\item $(A_1, S^r(\mathrm{Std}))$ for $r\in\N$;
\item $(A_1, S^{r}(\mathrm{Std})\oplus S^{r-1}(\mathrm{Std}))$ for $r\in\N$;
\item $(A_1 \times A_1, (\mathrm{Std} \otimes \mathbb{1}) \oplus (\mathbb{1}\otimes \mathrm{Std}))=(D_2, \mathrm{Spin})$;
\item $(B_2, \mathrm{Std}\oplus\mathrm{Spin})$;
\item $(B_m, \mathrm{Spin})$ for $m\geq 2$;
\item $(A_3, \mathrm{Std}\oplus \mathrm{Std}^\vee) = (D_3, \mathrm{Spin})$;
\item $(D_4, \mathrm{Spin})$ or $(D_4, \mathrm{Std}\oplus\mathrm{Spin}^+)$ or $(D_4, \mathrm{Std}\oplus\mathrm{Spin}^-)$;
\item $(D_m, \mathrm{Spin})$ for $m\geq 5$.
\end{enumerate}
\item If $(\bG_i,V_i)$ in (ii) is the self-dual irreducible representation of $A_2$ 
of highest weight $(r,r)\in\Z_{\geq0}^2$ (with dimension $(r+1)^3$), then $(\bH_i,W_i)$
is one of the following:
\begin{enumerate}[(a)]
\item $(A_1^S\times A_1^L, \bigoplus_{j=0}^{r}[S^j(\mathrm{Std})\otimes S^j(\mathrm{Std})]
\oplus\bigoplus_{j=0}^{r-1}[(S^{2r-j}(\mathrm{Std})\otimes S^j(\mathrm{Std})])$ for each $r$;
\item $(A_2^L, \mathrm{Std}\oplus \mathrm{Std}^\vee\oplus \mathbb{1}^{\oplus 2})$ when $r=1$;
\item $(A_2^L, S^2(\mathrm{Std})\oplus S^2(\mathrm{Std})^\vee\oplus\mathrm{Adj}\oplus \mathrm{Std}\oplus \mathrm{Std}^\vee\oplus \mathbb{1})$ when $r=2$;
\item $(A_2^L, S^3(\mathrm{Std})\oplus S^3(\mathrm{Std})^\vee\oplus \Lambda^2(S^2(\mathrm{Std})) \oplus \Lambda^2(S^2(\mathrm{Std}))^\vee\oplus S^2(\mathrm{Std})\oplus S^2(\mathrm{Std})^\vee\oplus\mathbb{1}^{\oplus 2})$
when $r=3$;
\item $(G_2,\mathrm{Std}\oplus \mathbb{1})$ when $r=1$, where $\mathrm{Std}$ is the $7$-dimensional irreducible representation; 
\item the $27$-dimensional irreducible representation of $G_2$ when $r=2$.
\end{enumerate}
Here, $A_2^S$, $A_2^L$, $A_1^S+ A_1^L$ correspond to the proper rank $2$ 
root subsystems\footnote{The superscripts $S$ and $L$ stand
for short and long roots.} of the $G_2$-root system
when $A_2$ is identified with $A_2^S$. 
\item If $(\bG_i,V_i)$ in (ii) is the self-dual irreducible representation of $A_3$ 
of highest weight $(a,b,0)\in\Z_{\geq0}^3$ where $a\geq b$, then $(\bH_i,W_i)$
is one of the following:
\begin{enumerate}[(a)]
\item $(C_3,\St)$ when $(a,b,0)=(1,0,0)$;
\item $(C_3,\Lambda^2(\St))$ when $(a,b,0)=(1,1,0)$;
\item the $64$-dimensional irreducible representation of $C_3$ when $(a,b,0)=(2,1,0)$;
\item the restrictions of (a)--(c) to the two rank $3$ semisimple subalgebras of $C_3$ below:
$$A_1^L\times A_1^L\times A_1^L ~\subset~ A_1^L\times B_2;$$
\item a uniquely determined representation $W_{a,b,0}$ of $A_1^L\times A_1^S\times A_1^S$ for each $(a,b,0)$, 
not equivalent to any representation of $A_1^L\times A_1^L\times A_1^L$ in (d).
\end{enumerate}
Here,  $D_3$, $A_1^L + B_2$, $A_1^L+ A_1^L+ A_1^L$, and $A_1^L+ A_1^S+ A_1^S$
correspond to the proper rank $3$ root subsystems of the $C_3$-root system when $A_3$ is identified with $D_3$.
\end{enumerate}
\end{thm}

\begin{remark}\label{rm1}~
\begin{enumerate}[(1)]
\item The subgroup $\bG_1$ is generated by all almost simple subgroups of $\bG$ of type $A_1$.
If the number $t=0$, then $\bG_1$ is singleton and $(\bG_1,V_1)$ is one-dimensional trivial. 
\item The symbol $\mathrm{Std}$ (resp. $\mathrm{Adj}$, $\mathrm{Spin}$, $\mathbb 1$) 
denotes the standard (resp. adjoint, spin, one-dimensional trivial) representation, e.g., $(B_2,\mathrm{Std})$
is the standard representation of $\mathfrak{so}(5)$.
Given a representation $V$, denote by $S^r V$ (resp. $\Lambda^r V$, $V^\vee$) the $r$th symmetric power 
(resp. $r$th alternating power, dual) of $V$.
\item In Theorem \ref{main1}(iii), the \emph{set of lengths} $\mathcal L_{W_1}$
(see Definition \ref{rectdef} and Table 2)  controls which factors (a)--(h) 
can show up in the tensor decomposition of $(\bH_1,W_1)$.
\item Given a rank $r$ semisimple Lie algebra $\Lieg$ with root system $\Phi$, there is a one-one correspondence 
between rank $r$ semisimple subalgebras $\Lieg'\subset\Lieg$ and rank $r$ \textit{closed} root subsystems $\Phi'\subset \Phi$ 
\cite[Chapter 6 $\mathsection1.2$]{GOV94}. Hence, only the proper root subsystems
$$A_2^L,~A_1^S+ A_1^L\subset G_2\hspace{.2in}\text{and}\hspace{.2in} A_1^L+ A_1^L+ A_1^L\subset A_1^L+B_2\subset C_3$$ 
in Theorem \ref{main1}(iv),(v) are given by some semisimple subalgebras of $G_2$ and $C_3$.
By restricting $G_2$-representations in (iv-e,f) to the subalgebras $A_2^L$ and $A_1^S\times A_1^L$,
we obtain (iv-a,b,c) when $r=1,2$. This idea is apparent in (v-d).
\item A self-dual irreducible representation of $\SL_{4,\C}$ (type $A_3$) 
always factors through $\SL_{4,\C}/\{\pm I\}\simeq\SO_{6,\C}$.
The coordinate system for the highest weight $(a,b,0)$ in Theorem \ref{main1}(v) is chosen
so that $(\pm 1,0,0)$, $(0,\pm1,0)$, $(0,0,\pm1)$ are the six weights of 
the representation $(\SO_{6,\C},\St)$ with highest weight $(1,0,0)$. The representations of $A_1\times A_1\times A_1$ 
in (d) and (e)  that
have the same formal character as $(\SO_{6,\C},\St)$ are
$$(\SL_2\times\SL_2\times\SL_2,\St\oplus\St\oplus\St)\hspace{.2in}\text{and}\hspace{.2in}(\SL_2\times\SO_4, \St\oplus\St).$$
\item The family $\{W_{a,b,0}\}$ in Theorem \ref{main1}(v-e) is obtained by matching the
self-dual representations of $\SO_{6,\C}$ with the corresponding representations of $\SL_{2,\C}\times\SO_{4,\C}$ (Theorem \ref{SO6id}),
a result that may be of independent interest.
\end{enumerate}
\end{remark}

Under exact conditions on the external tensor factors $(\bG_i,V_i)$, 
the question \textbf{Q2} has an affirmative answer by Theorem \ref{main1} and Corollary \ref{classcor}.

\begin{cor}\label{cor1}
Let $\bG$ and $\bH$ be connected semisimple subgroups of $\GL_{n,\C}$ that 
have the same formal character. Suppose $\bG$ is of type $A$ and irreducible on $\C^n$, and
 the following conditions are satisfied.
\begin{enumerate}[(a)]
\item If $t>0$, then $(\bG_1,V_1)=(A_1^t, \bigotimes_{j=1}^t S^{r_j}(\mathrm{Std}))$ such that 
$r_j$ is odd for all $j$ and there is at most one $r_j=1$.
\item For any $i>1$, $(\bG_i, V_i)$ is not an irreducible self-dual representation of $A_2$ or $A_3$.
\end{enumerate}
Then $\bG$ and $\bH$ are conjugate in $\GL_{n,\C}$.
\end{cor}

\subsection{Determining monodromy groups of compatible systems}\label{1.2}

\subsubsection{}\label{1.2.1}
Let $K$ (resp. $E$) be a number field and $\Sigma_K$ (resp. $\Sigma_E$) be its set of finite places.
Let $\overline K$ be an algebraic closure of $K$ and $\Gal_K:=\Gal(\overline K/K)$ 
be the absolute Galois group equipped with the Krull topology. 
Given a place $\lambda\in\Sigma_E$, denote by $\ell$ the residue characteristic of $\lambda$.
There exists a topological field isomorphism $\overline E_\lambda\simeq \overline \Q_\ell$.
Given a rational prime $\ell$, let $S_\ell\subset\Sigma_K$ be
the finite subset of places dividing $\ell$.

\begin{defi}\label{Galrepn}
A $\lambda$-adic representation of $K$
is a continuous group homomorphism 
$$\rho_\lambda:\Gal_K\to\GL_n(\overline E_\lambda).$$
The \emph{algebraic monodromy group} $\bG_{\rho_\lambda}$ (or denoted $\bG_\lambda$ for simplicity) of $\rho_\lambda$ is 
the closed subgroup of $\GL_{n,\overline E_\lambda}$ defined as
the Zariski closure of the Galois image $\rho_\lambda(\Gal_K)$ in $\GL_{n,\overline E_\lambda}$.
\end{defi}

\begin{defi}\label{csdef}
A family of ($n$-dimensional) $\lambda$-adic representations of $K$ indexed by $\lambda\in\Sigma_E$,
\begin{equation}\label{cs}
\{\rho_\lambda:\Gal_K\to\GL_n(\overline E_\lambda)\}_{\lambda\in\Sigma_E},
\end{equation}
is said to be  an \emph{$E$-compatible system} of $K$ 
if there exist a finite subset $S\subset\Sigma_K$ and 
for each $v\in\Sigma_K\backslash S$ a polynomial $P_v(T)\in E[T]$ such that 
the following conditions hold.
\begin{enumerate}
        \item[(a)] For each $\lambda\in\Sigma_E$, the representation $\rho_{\lambda}$ is unramified 
				at every $v\in \Sigma_K\backslash (S\cup S_\ell)$. 
        \item[(b)] For each $\lambda\in\Sigma_E$ and $v\in \Sigma_K\backslash (S\cup S_\ell)$,  
				the characteristic polynomial of $\rho_{\lambda}(\mathrm{Frob}_v)$ 
				(the Frobenius class at $v$) satisfies
        \begin{align*}\label{Frobpoly}
            \det(\rho_{\lambda}(\mathrm{Frob}_v)-T\cdot \mathrm{id})=P_v(T) \in E[T].
        \end{align*}
    \end{enumerate}
The family $\{\rho_\lambda\}$ is said to be 
	\begin{itemize}
	\item \emph{semisimple} if $\rho_\lambda$ is semisimple for each $\lambda\in\Sigma_E$;
		\item \emph{irreducible} if $\rho_\lambda$ is irreducible for each $\lambda\in\Sigma_E$;
		\item \emph{strongly $E$-compatible} if $\{\rho_\lambda\}$ is an $E$-compatible 
		system, and up to some change of coordinates, $\rho_\lambda(\Gal_K)\subset\GL_n(E_\lambda)$
		for each $\lambda\in\Sigma_E$.
		\end{itemize}
\end{defi}

Compatible systems  
can be attached to the $\ell$-adic cohomology groups of smooth projective varieties defined over number fields $K$ \cite{De74}
and regular algebraic cuspidal automorphic representations of $\GL_n(\A_K)$
when $K$ is a totally real or CM number field \cite{BLGGT14},\cite{HLTT16},\cite{Sc15}. 
The former \emph{geometric} (resp. latter \emph{automorphic}) compatible systems are conjectured to be semisimple 
by Grothendieck-Serre \cite[Question 9.3]{Ser94} (resp. irreducible, see \cite{Ram08}).
By replacing $E$ with a larger number field, we can always assume a semisimple $E$-compatible system 
to be strongly $E$-compatible, see \cite[Theorem 1.3]{BH26}.

Suppose $\{\rho_\lambda\}$ in \eqref{cs} is a semisimple $E$-compatible system.
The algebraic monodromy group $\bG_\lambda\subset\GL_{n,\overline E_\lambda}$ is a reductive subgroup.
If $\{\rho_\lambda\}$ is in addition strongly $E$-compatible, then $\bG_\lambda$ is naturally 
a reductive subgroup of $\GL_{n,E_\lambda}$  by the Brauer-Nesbitt theorem.
For each $\lambda\in\Sigma_E$, let $\iota_\lambda:\overline E_\lambda\simeq \C$ be a field isomorphism and define
\begin{itemize}
\item $\bG_\lambda^\circ$ as the identity component of $\bG_\lambda$;
\item $\bG_\lambda^{\der}:=[\bG_\lambda^\circ,\bG_\lambda^\circ]$ the derived subgroup (semisimple part) of $\bG_\lambda^\circ$;
\item $\bG_{\lambda,\C}:=\bG_\lambda\times_{\iota_\lambda}\C$ and $\bG_{\lambda,\C}^{\der}:=\bG_\lambda^{\der}\times_{\iota_\lambda}\C$ 
the subgroups of $\GL_{n,\C}$ after base change.
\end{itemize}

\noindent We are interested in the following question on the algebraic monodromy groups. \medskip

\noindent \textbf{Q3}. ($\lambda$-independence of $\bG_\lambda\subset\GL_{n,\overline E_\lambda}$)
\begin{enumerate}[(i)]
\item Is the conjugacy class of the reductive subgroup $\bG_{\lambda,\C}\subset \GL_{n,\C}$ independent of $\lambda\in\Sigma_E$?
\item If $\{\rho_\lambda\}$ is strongly $E$-compatible,
does there exist a reductive subgroup $\bG\subset\GL_{n,E}$ such that 
$\bG\times_E E_\lambda$ and $\bG_\lambda$ are conjugate in $\GL_{n,E_\lambda}$
for all $\lambda\in\Sigma_E$?
\end{enumerate}

When $\rho_\lambda$ is abelian for some $\lambda$, the answer to \textbf{Q3}(ii) is affirmative \cite{Ser98}.
When the compatible system is given by the $\ell$-adic cohomology groups of a smooth projective variety,  
 Serre asked if the common model $\bG\subset\GL_{n,\Q}$ in \textbf{Q3}(ii) 
can be given by some \emph{motivic Galois group} \cite[Question 3.2]{Ser94}. While \textbf{Q3} remains largely open,
it has been studied in several specific cases, see \cite{LP95},\cite{Pi98} for abelian varieties 
(also Zarhin's conjecture on the weights of Lie algebra \cite{Za85} and a survey \cite{Mo17} on the Mumford-Tate conjecture \cite{Mum66}), 
\cite{LP92},\cite{Hui25} for irreducible $\{\rho_\lambda\}$, 
and \cite{Hui18,HL24,HL26} for certain type $A$ representations.
Nevertheless, we have the following general $\lambda$-independence results.

\begin{thm}\label{Serre-Hui}
Let $\{\rho_\lambda:\Gal_K\to\GL_n(\overline E_\lambda)\}_{\lambda\in\Sigma_E}$ be a semisimple $E$-compatible system 
of a number field $K$ with algebraic monodromy groups $\{\bG_\lambda\subset\GL_{n,\overline E_\lambda}\}$.
\begin{enumerate}[(i)]
\item (\cite{Ser81}) The component group $\bG_\lambda/\bG_\lambda^\circ$ is independent of $\lambda$.
\item (\cite{Ser81}) The formal character of $\bG_{\lambda,\C}\subset\GL_{n,\C}$ is independent 
of $\lambda$\footnote{If $\{\rho_\ell\}$ is the compatible system attached to the $\ell$-adic Tate modules of 
an abelian variety defined over a global field of finite characteristic $p>2$, Zarhin proved that the rank of the 
algebraic monodromy group $\bG_\ell$ is independent of $\ell$ \cite{Za79}.}.
\item (\cite{Hui13}) The \emph{formal bi-character} of $\bG_{\lambda,\C}\subset\GL_{n,\C}$ 
is independent of $\lambda$\footnote{The formal bi-character of a reductive subgroup $\bG\subset\GL_{n,\C}$
is defined as the conjugacy class in $\GL_{n,\C}$ of the chain $\bT^{\ss}\subset\bT$ of subtori, 
where $\bT$ is a maximal torus of $\bG$ and $\bT^{\ss}$ is a maximal torus of the semisimple part $\bG^{\der}=[\bG^\circ,\bG^\circ]$.}. 
In particular, the formal character of the semisimple subgroup $\bG_{\lambda,\C}^{\der}\subset\GL_{n,\C}$ is independent of $\lambda$.
\end{enumerate}
\end{thm}

We say that the compatible system $\{\rho_\lambda\}$ is \emph{connected} if $\bG_\lambda$
is connected for some $\lambda$, or equivalently, for all $\lambda$ by Theorem \ref{Serre-Hui}(i).
Thus, there exists a finite extension $L/K$ 
such that $\{\rho_\lambda|_{\Gal_L}\}_{\lambda\in\Sigma_E}$
is connected.

\subsubsection{}\label{1.2.2}
As Theorem \ref{Serre-Hui}(iii) 
asserts that the formal character of the connected semisimple 
subgroup $\bG_{\lambda,\C}^{\der}\subset\GL_{n,\C}$ is independent of $\lambda$,
we can apply the solution to \textbf{Q2} (or \textbf{Q1'}) to study \textbf{Q3}(i). 
For instance, Theorem \ref{main2} follows from Corollary \ref{cor1} directly.

\begin{thm}\label{main2}
Let $\{\rho_\lambda:\Gal_K\to\GL_n(\overline E_\lambda)\}_{\lambda\in\Sigma_E}$ be a connected semisimple $E$-compatible system 
of a number field $K$ with algebraic monodromy groups $\{\bG_\lambda\subset\GL_{n,\overline E_\lambda}\}$. 
Suppose $\bG_{\lambda_0,\C}^{\der}\subset\GL_{n,\C}$ is of type $A$ 
and irreducible for some $\lambda_0\in\Sigma_E$,
and the external tensor decomposition of the faithful irreducible representation 
$(\bG_{\lambda_0,\C}^{\der},\C^n)$ does not contain the following as tensor factors:
\begin{enumerate}[(a)]
\item $(A_1\times A_1, \St\otimes \St)$;
\item any old dimensional irreducible representation of $A_1$;
\item any self-dual irreducible representation of $A_2$ or $A_3$.
\end{enumerate}
Then the conjugacy class of $\bG_{\lambda,\C}\subset\GL_{n,\C}$ is independent of $\lambda$
and $\rho_\lambda$ is irreducible for all $\lambda$.
\end{thm}

By employing a similar strategy as in \cite{HL26} 
(to construct some auxiliary type $A_1$ compatible system $\{\phi_\lambda\}$), 
we deduce the following $\lambda$-independence result
for \emph{regular strictly compatible systems} (Definition \ref{wcsdef}) of totally real fields.

\begin{thm}\label{main3}
Let $\{\rho_\lambda:\Gal_K\to\GL_n(\overline E_\lambda)\}_{\lambda\in\Sigma_E}$ be a connected semisimple $E$-compatible system 
of a number field $K$ with algebraic monodromy groups $\{\bG_\lambda\subset\GL_{n,\overline E_\lambda}\}$. 
Suppose $\bG_{\lambda_0,\C}^{\der}\subset\GL_{n,\C}$ is of type $A$ 
and irreducible for some $\lambda_0\in\Sigma_E$,
and the the following conditions hold:
\begin{enumerate}[(a)]
\item $K$ is totally real;
\item $n$ is not divisible by $4$ or $6$ or $9$;
\item $\{\rho_\lambda\}$ is strictly compatible and regular.
\end{enumerate}
Then the following assertions hold.
\begin{enumerate}[(i)]
\item The conjugacy class of $\bG_{\lambda,\C}\subset\GL_{n,\C}$ is independent of $\lambda$.
\item The representation $\rho_\lambda$ is irreducible for all $\lambda$.
\item The representation $\rho_\lambda$ is residually irreducible for almost all $\lambda$.\\
\end{enumerate} 
\end{thm}

\begin{remark}~
 If $K$ is totally real or CM, the compatible system of $K$ attached to a
regular algebraic polarized cuspidal automorphic representation of $\GL_n(\A_K)$
is strictly compatible and regular, see \cite[$\mathsection2.1$]{BLGGT14}.
\end{remark}

\subsection{Organization of the article}\label{1.3}
We outline the remaining sections of the article.

Sections $2$ to $5$ are devoted to the proof of  Theorem \ref{main1}, the main classification result.
Let $\bG$ and $\bH$ be connected semisimple subgroups of $\GL_{n,\C}$ that share a 
common maximal torus $\bT\subset\GL_{n,\C}$. 
In section $2$, we recall the root system $\Psi_\bT$ (depending only on $\bT$) constructed in \cite{Yu16}
that contains the root systems $\Phi_\bG$ and $\Phi_\bH$ of the respective groups as equal-rank subsystems.
A key feature of $\Psi_\bT$ is that an orthogonal decomposition $\Psi_\bT=\coprod_i \Psi_i$ induces the tensor decompositions
$V:=(\bG,\C^n)=\bigotimes_i(\bG_i,V_i)$ and $W:=(\bH,\C^n)=\bigotimes_i(\bH_i,W_i)$
such that $V_i$ and $W_i$ have the same formal character for all $i$.
When $\bG$ is of type $A$ and $V$ is irreducible, the root system $\Phi_\bG$ 
is precisely $\Psi_\bT^\circ$ (the short roots), which imposes strong restrictions to 
$\Phi_\bH$ and $V$. 
These results reduce the classification of $W$ to the following three cases:
\begin{enumerate}[(1)]
\item $\mathrm{Lie}(\bG)=A_1^t$ for some $t\in\N$;
\item $\mathrm{Lie}(\bG)=A_2$ and $V$ is self-dual;
\item $\mathrm{Lie}(\bG)=A_3$ and $V$ is self-dual,
\end{enumerate}
Section $3$ handles case (1) by applying the classification of rectangular representations \cite{HL26}, while
sections $4$ and $5$ address the remaining cases through a detailed study of the geometry of the weights of
the self-dual irreducible representations of $A_2$ and $A_3$.

Finally, Theorem \ref{main3} is proved in section $6$ 
 by combining the classification in Theorem \ref{main1} with various results
for strictly compatible systems of $\lambda$-adic representations,
such as potential automorphy, $\lambda$-independence, and big image results.
The main focus is on the  $A_1$-part of the algebraic monodromy group $\bG_\lambda$.

\section{Formal characters of type $A$ irreducible  representations}\label{2}
Fix a subtorus $\bT\subset\GL_{n,\C}$ and define the following notation.

\begin{defi}\label{notiondef}~
\begin{itemize}
\item $\Lambda:=\mathrm{Hom}(\bT,\C^\times)$ as the character group of $\bT$;
\item $\Xi\subset\Lambda$ as the multiset of weights of the tautological representation $\bT\hto\GL_{n,\C}$;
\item the family $\mathcal S_\bT$ of subgroups of $\GL_{n,\C}$:
\begin{equation*}\label{ST}
\mathcal S_\bT:=\{ \bH:~\bH\subset \GL_{n,\C}~\text{is connected reductive and~}\bT\subset\bH~\text{is a maximal torus}\};
\end{equation*}
\item $\Gamma^\circ:=N(\bT)/Z(\bT)$, where $N(\bT)$ and $Z(\bT)$ are 
respectively the normalizer and centralizer of $\bT$ in $\GL_{n,\C}$.
Note that (finite) $\Gamma^\circ$ acts naturally on $\Lambda$ (resp. $\Xi$, $\mathcal S_\bT$).
\end{itemize}
\end{defi}

\subsection{Root system $\Psi_\bT$ attached to formal character}
For $\bH\in \mathcal S_\bT$, let $\Phi_{\bH}\subset \Lambda$ be the \emph{root system} 
with respect to $\bT$.  
In general, the family $\mathcal S_\bT$ has no maximal element with respect to inclusion.
However, Yu constructed a (large) root system $\Psi_\bT\subset\Lambda$ in \cite[$\mathsection3$]{Yu16} 
that contains $\Phi_{\bH}$ as a subsystem for each $\bH\in \mathcal S_\bT$.
This provides a framework to study \textbf{Q1'} and specifically \textbf{Q2}.
In this subsection, we present the construction and some properties of 
the root system $\Psi_\bT$ (Definition \ref{rs'}), following closely \cite[$\mathsection\mathsection2,3$]{Yu16}.

\subsubsection{}\label{2.1.1}
Let $V_\R$ be a $k$-dimensional real vector space ($k\geq 1$), equipped with a positive definite inner product $(\cdot,\cdot)$.
For a non-zero $\alpha\in V_\R$, define the reflection map
$s_\alpha: V_\R\to V_\R$ by 
\begin{equation}\label{reflect}
s_\alpha(v):=v-\frac{2(v,\alpha)}{(\alpha,\alpha)}\alpha.
\end{equation}

\begin{defi}\label{rs1}
A root system in the vector space $V_\R$ is a finite set $\Phi$ of non-zero vectors (called roots) in $V_\R$ 
satisfying the following conditions.
\begin{enumerate}[(1)]
\item For any two roots $\alpha$ and $\beta$ in $\Phi$, 
the element $s_\alpha(\beta)\in\Phi$.
\item (Integrality): For any two roots $\alpha$ and $\beta$ in $\Phi$, the number 
$\frac{2(\beta,\alpha)}{(\alpha,\alpha)}\in\Z$.
\end{enumerate}
\end{defi} 

The \emph{Weyl group} $W_\Phi$ of the root system $\Phi$ 
is defined as the (orthogonal) subgroup of $\GL(V_\R)$
generated by the reflections $s_\alpha$ for all roots $\alpha$;
$W_\Phi$ is finite since it preserves $\Phi$ by the condition (1).
The \emph{rank} of $\Phi$ is the dimension of $\mathrm{Span}_\R \Phi$ in $V_\R$.
We say that $\Phi$ is 
\begin{itemize}
\item \emph{reduced} if $\alpha\in\Phi$ implies that $\R\alpha\cap \Phi=\{\alpha,-\alpha\}$;
\item \emph{semisimple} if $\Phi$ spans $V_\R$;
\item \emph{irreducible} if $W_\Phi$ is irreducible on $V_\R$.
\end{itemize}

Every semisimple root system $\Phi$ decomposes uniquely into an \emph{orthogonal coproduct} of irreducible root (sub)systems, called
\emph{irreducible components}. A root $\alpha\in\Phi$ is said to be \emph{short} if $\alpha$ is short 
in its irreducible component. The set of short roots of $\Phi$, denoted by $\Phi^\circ$,
is likewise a semisimple root system \cite[$\mathsection2$ Lemma 2]{LP90}.
Below is a classification of irreducible root systems $\Phi$, 
together with their subsystems of short roots $\Phi^\circ$, where $m$ is any positive integer.\medskip

\begin{center}
\begin{tabular}{|c|c|c|c|c|c|c|c|c|c|c|} \hline
$\Phi$        & $A_m$  & $BC_m$ & $B_{m+1}$ & $C_{m+2}$ & $D_{m+3}$ & $E_6$& $E_7$& $E_8$& $F_4$& $G_2$ \\ \hline
$\Phi^\circ$  & $A_m$ & $mA_1$ & $(m+1)A_1$& $D_{m+2}$& $D_{m+3}$& $E_6$& $E_7$& $E_8$& $D_4$& $A_2^S$\\ \hline
\end{tabular}
\end{center}
\begin{center}
Table  $1$
\end{center}
\vspace{.1in}

\begin{remark}\label{AAA}~
\begin{enumerate}[(1)]
\item In Table 1,  $mA_1=\overbrace{A_1+\cdots+A_1}^{m~\text{times}}$ (coproduct) and only $BC_m$ is non-reduced.
\item If a root system $\Phi$ is of type $A$ (i.e., its irreducible components belong to the $A_m$-family)
and $\Phi'\subset\Phi$ is a root subsystem of the same rank, then $\Phi=\Phi'$.
\end{enumerate}
\end{remark}

\subsubsection{}
Let $L$ be a lattice of rank $k\geq 1$, equipped with a positive definite inner product $(\cdot,\cdot)$ on
$L_\R:=L\otimes\R$. Define reflection $s_\alpha: L_\R\to L_\R$ for non-zero $\alpha\in L_\R$ as in \eqref{reflect}.

\begin{defi}\label{rs2}
A root system in the lattice $L$ is a finite set $\Phi$ of non-zero vectors in $L$ 
satisfying the following conditions.
\begin{enumerate}[(1)]
\item For any two roots $\alpha$ and $\beta$ in $\Phi$, 
the element $s_\alpha(\beta)\in\Phi$.
\item (Strong integrality): For any root $\alpha\in\Phi$ 
and any vector $\lambda\in L$, the number 
$\frac{2(\lambda,\alpha)}{(\alpha,\alpha)}\in\Z$.
\end{enumerate}
\end{defi}  

For $\alpha\in\Phi$, the conditions (1) and (2) imply that the reflection $s_\alpha$ preserves $\Phi$ and $L$.
The Weyl group $W_\Phi$ of the root system $\Phi$ in $L$ is defined as the subgroup of $\mathrm{Aut}(L)$ 
generated by the reflections $s_\alpha$; it is a finite group preserving $\Phi$.
A root system in the lattice $L$ naturally gives rise to a root system in the vector space $L_\R$.

\subsubsection{}
Recall the notation $\Lambda,\Xi,\mathcal S_\bT,\Gamma^\circ$ in Definition \ref{notiondef} depending on $\bT\subset\GL_{n,\C}$.
We construct a positive definite inner product $(\cdot,\cdot)$ on $\Lambda_\R:=\Lambda\otimes\R$
depending only on the subtorus $\bT\subset\GL_{n,\C}$ as follows.

First, define a positive definite inner product $(\cdot,\cdot)^*$ on the co-character space $\mathrm{Hom}(\C^\times,\bT)\otimes\R$ 
by the formula
\begin{equation}\label{innerproduct}
(x,y)^*:=\sum_{\lambda\in\Xi}\lambda(x)\lambda(y).
\end{equation}
Then $(\cdot,\cdot)^*$ and the perfect pairing between $\Lambda=\mathrm{Hom}(\bT,\C^\times)$ and $\mathrm{Hom}(\C^\times,\bT)$
induce a positive definite inner product $(\cdot,\cdot)$ on $\Lambda_\R$.
Since $\Xi$ is invariant under $\Gamma^\circ$, it follows from \eqref{innerproduct} that the action of $\Gamma^\circ$ 
on the inner product space $\Lambda_\R$ is orthogonal. 
Now, We can construct some root systems in the lattice $\Lambda$ (Definition \ref{rs2}).

\begin{prop}\label{maxrs}\cite[Proposition 2.6]{Yu16}
The set $\Psi_\bT^{max}:=\{\alpha\in\Lambda\backslash\{0\}:~\frac{2(\lambda,\alpha)}{(\alpha,\alpha)}\in\Z,~\forall\lambda\in\Lambda\}$
is a root system in the lattice $\Lambda$ that contains
all other root systems in $\Lambda$, i.e., $\Psi_\bT^{max}$ is the maximal root system in $\Lambda$.
\end{prop}

For a connected reductive subgroup $\bH\in\mathcal S_\bT$, 
the root system of $\bH$ with respect to the maximal torus $\bT$ 
is a root system $\Phi_\bH$ in $\Lambda$.
Moreover, the Weyl group $W_\bH:=W_{\Phi_\bH}$ is naturally  a subgroup of $\Gamma^\circ$.

\begin{defi}\label{rs'}
Define $\Psi_\bT$ as the root subsystem of $\Psi_\bT^{max}$ (Proposition \ref{maxrs})
generated by the root systems $\Phi_\bH$ for all $\bH\in\mathcal S_\bT$.
\end{defi}

The inclusion $\Psi_\bT\subset \Psi_\bT^{max}$ can be proper: if $\bT$ is a maximal torus of $\SL_{2,\C}\subset \GL_{2,\C}$,
then $\Psi_\bT=A_1$ and  $\Psi_\bT^{max}=BC_1$.
As $\mathcal S_\bT$ is invariant under $\Gamma^\circ$, the root system $\Psi_\bT$
is also invariant under $\Gamma^\circ$. We collect two facts about $\Psi_\bT$.

\begin{prop}\label{twofacts}\cite[Proposition 3.3 and Corollary 3.4]{Yu16}
\begin{enumerate}[(i)]
\item The root system $\Psi_\bT=\bigcup_{\bH\in\mathcal S_\bT}\Phi_\bH$.
\item The Weyl group $W_{\Psi_\bT}$ is contained in $\Gamma^\circ$.
\end{enumerate}
\end{prop}

\subsection{Tensor decompositions with respect to $\Psi_{\bT}$}
Let $\bG,\bH\in \mathcal S_\bT$ be semisimple subgroups. 
In this subsection, we study the root (sub)systems $\Phi_\bG,\Phi_\bH\subset \Psi_\bT$
and show that the two representations $(\bG,\C^n)$ and $(\bH,\C^n)$ admit \emph{good} external tensor decompositions
with respect to $\Psi_{\bT}$ if $(\bG,\C^n)$ is irreducible (Proposition \ref{repndecompose}).

\subsubsection{}

We first record two crucial results on root systems, which will be used later.

\begin{prop}\label{invroots}(Invariance of roots criterion, \cite[Proposition 3.9]{Hui18})
If the root systems $\Phi_\bG$ and $\Phi_\bH$ of the semisimple groups $\bG$ and $\bH$
coincide in $\Lambda$, then $\bG$ and $\bH$ are conjugate in $\GL_{n,\C}$.
\end{prop}

\begin{prop}\label{contain}
If $\bG$ is irreducible on $V=\C^n$, then $\Psi_\bT^\circ\subset\Phi_\bG\subset\Psi_\bT$.
\end{prop}

\begin{proof}
It suffices to show the first inclusion. The multiset
$$\Xi-\Xi:=\{\lambda_1-\lambda_2:~(\lambda_1,\lambda_2)\in\Xi\times\Xi\}$$
consists of the weights of the representation $V\otimes V^\vee$.
For any $\alpha\in\Psi_\bT$, Proposition \ref{twofacts}(i) asserts that $\alpha\in\Phi_{\bH'}$
for some $\bH'\in\mathcal S_\bT$.
Since the adjoint representation of $\bH'$ is always a subrepresentation of 
$\bH'\to\GL(V\otimes V^\vee)$, we obtain $\alpha\in \Xi-\Xi$, which implies 
\begin{equation}\label{in1}
\Psi_\bT\subset\Xi-\Xi.
\end{equation}
Since $\bG$ is irreducible on $V$, we can choose a highest weight $\mu\in\Xi$.
By the highest weight theory, any weight in $\Xi$ is $\mu$ subtracting some positive roots.
Thus, we obtain
\begin{equation}\label{in2}
\Xi-\Xi\subset \Z\Phi_\bG.
\end{equation}
Since $\Phi_\bG\subset\Psi_\bT$, it follows from \eqref{in1} and \eqref{in2} that $\Z\Phi_\bG= \Z\Psi_\bT$.
Hence, \cite[$\mathsection4$ Lemma(a)]{LP90} (reducing to $\Psi_\bT$ irreducible) implies $\Psi_\bT^\circ\subset\Phi_\bG$.
\end{proof}

\subsubsection{}
Since $\Phi_\bG,\Phi_\bH\subset \Psi_\bT$ and all three root systems have the same rank,
an orthogonal coproduct
\begin{equation}\label{Psidecompose}
\Psi_\bT=\coprod_{j\in J} \Psi_j
\end{equation}
of $\Psi_\bT$ into root subsystems leads to two orthogonal coproducts
\begin{align}\label{rootdecompose}
\begin{split}
\Phi_\bG=\coprod_{j\in J} (\Phi_\bG\cap \Psi_j) \hspace{.2in}\text{and}\hspace{.2in}\Phi_\bH=\coprod_{j\in J} (\Phi_\bH\cap \Psi_j),
\end{split}
\end{align}
which give two almost direct products ($\mathsection$\ref{1.1.3}) of connected semisimple groups
\begin{align}\label{gpdecompose}
\begin{split}
\pi_\bG:\prod_{j\in J} \bG_j\to \bG \hspace{.2in}\text{and}\hspace{.2in}\pi_\bH:\prod_{j\in J} \bH_j\to \bH.
\end{split}
\end{align}

For every $j\in J$, let $\bT_j\subset \bG_j$ (resp. $\bS_j\subset\bH_j$) 
be the maximal torus that maps into $\bT\subset \GL_{n,\C}$ via \eqref{gpdecompose}.
Then the restrictions $\pi_\bG:\prod_j \bT_j\to\bT$ and $\pi_\bH:\prod_j\bS_j\to \bT$
are isogenies of tori. By the constructions \eqref{rootdecompose} and \eqref{gpdecompose}, we obtain $\Z$-injections
\begin{equation}\label{weightspaceinj}
\bigoplus_{j\in J}\mathrm{Hom}(\bT_j,\C^\times) \stackrel{\pi_\bG^*}{\hookleftarrow}\Lambda \stackrel{\pi_\bH^*}{\hookrightarrow}\bigoplus_{j\in J}\mathrm{Hom}(\bS_j,\C^\times)
\end{equation}
such that the root systems $\Phi_{\bG_j}=\pi_\bG^*(\Phi_\bG\cap \Psi_j)$ and $\Phi_{\bH_j}=\pi_\bH^*(\Phi_\bH\cap \Psi_j)$ for all $j$.
These induce $\R$-isomorphisms 
\begin{equation}\label{weightspaceisom}
\bigoplus_{j\in J}\mathrm{Hom}(\bT_j,\C^\times)\otimes\R \stackrel{\pi_\bG^*\otimes\R}{\longleftarrow}\Lambda\otimes\R \stackrel{\pi_\bH^*\otimes\R}{\longrightarrow}\bigoplus_{j\in J}\mathrm{Hom}(\bS_j,\C^\times)\otimes\R
\end{equation}
that correspond the subspaces $\mathrm{Hom}(\bT_j,\C^\times)\otimes\R$ and $\mathrm{Hom}(\bS_j,\C^\times)\otimes\R$ for all $j$.

\begin{prop}\label{repndecompose}
If $\bG$ is irreducible on $\C^n$, then there exist external tensor decompositions
$$(\bG,\C^n)=\bigotimes_{j\in J}(\bG_j,V_j)\hspace{.2in}\text{and}\hspace{.2in}(\bH,\C^n)=\bigotimes_{j\in J}(\bH_j,W_j)$$
such that $(\bG_j,V_j)$ and $(\bH_j,W_j)$ have the same formal character for every $j\in J$.
If moreover $\Phi_\bG\cap\Psi_j=\Phi_\bH\cap\Psi_j$ for some $j$, then 
$(\bG_j,V_j)$ and $(\bH_j,W_j)$ are weakly equivalent.
\end{prop}

\begin{proof}
Since $(\bG,\C^n)$ is irreducible, we obtain faithful irreducible representations $(\bG_j,V_j)$ 
with weights given by $\Xi_{\bG_j}\subset \mathrm{Hom}(\bT_j,\C^\times)$ 
for all $j$
such that $(\bG,\C^n)=\bigotimes_{j\in J}(\bG_j,V_j)$ and 
\begin{equation}\label{Gweightdecompose}
\pi_\bG^*(\Xi)=\prod_{j\in J} \Xi_{\bG_j}
\end{equation}
as a direct product of multisets.
By  the subspaces correspondence in \eqref{weightspaceisom} for all $j$ and \eqref{Gweightdecompose},
for all $j$ the multiset
\begin{equation}\label{Hjmultiset}
\Xi_{\bH_j}:=(\pi_\bH^*\otimes\R)\circ (\pi_\bG^*\otimes\R)^{-1}(\Xi_{\bG_j})\subset \mathrm{Hom}(\bS_j,\C^\times)\otimes\R
\end{equation}
is also a direct product:
\begin{equation}\label{Hweightdecompose}
\pi_\bH^*(\Xi)=\prod_{j\in J} \Xi_{\bH_j}.
\end{equation}

Since the weights of $(\prod_{j\in J}\bH_j,\C^n)$ are given by $\pi_\bH^*(\Xi)$, the factorization \eqref{Hweightdecompose} implies 
the existence of representations $(\bH_j,W_j)$  with weights given by $\Xi_{\bH_j}\subset \mathrm{Hom}(\bS_j,\C^\times)$ for all $j$
such that $(\bH,\C^n)=\bigotimes_{j\in J}(\bH_j,W_j)$ (see \cite[Proposition 2.18]{HL26}).
Hence, $(\bH_j,W_j)$ is faithful for all $j$.
Since $\Xi_{\bG_j}$ and $\Xi_{\bH_j}$ are corresponded via \eqref{Hjmultiset}
and they generate  respectively $\mathrm{Hom}(\bT_j,\C^\times)$ and $\mathrm{Hom}(\bS_j,\C^\times)$ (by faithfulness),
we obtain from \eqref{weightspaceinj} an isomorphism
\begin{align}\label{jisom}
\begin{split}
\pi_\bH^*\circ (\pi_\bG^*)^{-1}:\mathrm{Hom}(\bT_j,\C^\times)\stackrel{\simeq}{\longrightarrow}\mathrm{Hom}(\bS_j,\C^\times)
\end{split}
\end{align}
that sends $\Xi_{\bG_j}$ to $\Xi_{\bH_j}$.
Hence, the faithful representations $(\bG_j,V_j)$ and $(\bH_j,W_j)$ have the same formal character for every $j$. 

Suppose $\Phi_\bG\cap\Psi_j=\Phi_\bH\cap\Psi_j$ for some $j$.
Since the isomorphism \eqref{jisom} sends $\Xi_{\bG_j}$ to $\Xi_{\bH_j}$ and $\Phi_{\bG_j}$ to $\Phi_{\bH_j}$,
we may assume $\bG_j$ and $\bH_j$ are subgroups of $\GL_{k,\C}$ sharing a common maximal torus $\bT_j$
such that the root systems $\Phi_{\bG_j}$ and $\Phi_{\bH_j}$
coincide in $\mathrm{Hom}(\bT_j,\C^\times)$. Then Proposition \ref{invroots} implies that $\bG_j$ and $\bH_j$
are conjugate in $\GL_{k,\C}$. Therefore, $(\bG_j,V_j)$ and $(\bH_j,W_j)$ are weakly equivalent.
\end{proof}

\subsection{Proof of Theorem \ref{main1}(i),(ii)}

\begin{prop}\label{shortfactor}
If $\bG$ is of type $A$ and irreducible on $\C^n$, then the following assertions hold.
\begin{enumerate}[(i)]
\item The subsystem of short roots $\Psi_\bT^\circ=\Phi_\bG$ is of type $A$.
\item Every irreducible component $\Psi_j$ of $\Psi_\bT$ is one of $\{A_m,B_m,BC_m,G_2,C_3\}$. 
\begin{enumerate}[(a)]
\item If $\Psi_j=A_m$, then $\Phi_\bG\cap \Psi_j=A_m$.
\item If $\Psi_j=B_m$, then $\Phi_\bG\cap \Psi_j=mA_1$.
\item If $\Psi_j=BC_m$, then $\Phi_\bG\cap \Psi_j=mA_1$.
\item If $\Psi_j=G_2$, then $\Phi_\bG\cap \Psi_j=A_2^S$.
\item If $\Psi_j=C_3$, then $\Phi_\bG\cap \Psi_j=D_3=A_3$.
\end{enumerate}
\end{enumerate}
\end{prop}

\begin{proof}
Since the root systems $\Psi_\bT^\circ\subset\Phi_\bG$ (Proposition \ref{contain}) have the same rank and $\Phi_\bG$ is of type $A$,
the first assertion holds (Remark \ref{AAA}(2)). The second assertion follows from the first and Table 1 in $\mathsection$\ref{2.1.1}.
\end{proof}

\noindent\textbf{Proof of Theorem \ref{main1}(i).}
Since $\bG$ is of type $A$ and irreducible on $\C^n$, Proposition \ref{shortfactor}(ii) implies 
that $\Psi_\bT$ has an orthogonal decomposition into root subsystems 
\begin{equation}\label{idecompose}
\Psi_\bT=\coprod_{1\leq i\leq s} \Psi_i
\end{equation} 
such that $\Psi_1$ is the union of the $A_1,B_m,BC_m$-components 
and  for each $i>1$, $\Psi_i$ is $A_m$ (for $m>1$) or $G_2$ or $C_3$.
By Proposition \ref{shortfactor}(ii), we obtain
 $\Phi_\bG\cap\Psi_1=tA_1$ for some $t\geq 0$ and for each $i>1$, one has $\Phi_\bG\cap\Psi_i=A_{m_i}$ for some $m_i>1$.
We are done by applying Proposition \ref{repndecompose} to \eqref{idecompose}.
Note that if $t=0$, then $\Phi_\bG\cap\Psi_1=\emptyset$ and we take $(\bG_1,V_1)$ to be the trivial representation
of the trivial group.\qed
\vspace{.1in}

\noindent\textbf{Proof of Theorem \ref{main1}(ii).}
 For $i>1$, the irreducible root system $\Psi_i$ in \eqref{idecompose} is 
 $A_{m}$ (for some $m>1$) or $G_2$ or $C_3$. 
In the $A_m$-case,  Proposition \ref{shortfactor}(ii-a) implies that
$$\Phi_{\bH_i}=\Phi_\bH\cap\Psi_i\subset\Psi_i=A_m=\Phi_\bG\cap\Psi_i=\Phi_{\bG_i}.$$
Since the root systems $\Phi_{\bH_i}\subset A_m=\Phi_{\bG_i}$ 
have the same rank, we obtain $\Phi_{\bH_i}=\Phi_{\bG_i}$ (Remark \ref{AAA}(2)). Hence, $(\bG_i,V_i)$ and $(\bH_i,W_i)$
are weakly equivalent by Proposition \ref{repndecompose}. 

When $\Psi_i=G_2$ or $C_3$, we obtain $\Phi_{\bG_i}=A_2$ or $A_3$ by Proposition \ref{shortfactor}(ii-d,e).
Since the Weyl group $W_{G_2}$ (resp. $W_{C_3}$) contains the inversion map $\vec x\mapsto -\vec x$, the (irreducible) representation $(\bG_i,V_i)$
is self-dual by Proposition \ref{twofacts}(ii).\qed

\section{Formal characters of type $A_1$ irreducible representations}\label{3}
After a quick review on rectangular representations and their classification \cite{HL26}, 
we prove Theorem \ref{main1}(iii).

\subsection{Rectangular representations}\label{3.1}
Let $\Lieg$ be a complex semisimple Lie algebra of rank $m\in\N$
and $\Liet$ be a Cartan subalgebra  of $\Lieg$. 
Denote by $\Lambda\simeq \Z^m$  the weight lattice of $\Lieg$ with respect to $\Liet$ and define
$$Z_d:=\{-d,-d+2,...,d-2,d\}\subset\R$$ 
for all $d\in\Z_{\geq 0}$. Given a finite dimensional Lie algebra representation $\psi:\Lieg\to\End(V)$,
denote by $\Xi\subset\Lambda$ the multiset of weights of the restriction $\psi|_\Liet$ (the formal character).

\begin{defi}\label{rectdef}
The Lie algebra representation $\psi:\Lieg\to\End(V)$ is said to be \textit{rectangular} if
\begin{enumerate}[(a)]
\item every weight in $\Xi$ is of multiplicity one;
\item there exist an $\R$-isomorphism $\iota:\Lambda\otimes\R\to \R^m$ and $d_1,d_2,...,d_m\in\Z_{\geq 0}$ such that 
$$\iota(\Xi)=Z_{d_1}\times Z_{d_2}\times \cdots \times Z_{d_m}.$$
\end{enumerate}
If $\psi$ is rectangular, the \textit{set of lengths} of $\psi$ is defined to be the multiset of $m$ elements:
$$\mathcal L_\psi:=\{|Z_{d_i}|=d_i+1:~1\leq i\leq m\}.$$
If $d_i=d$ for all $1\leq i\leq m$, we say that $\psi$ is \textit{hypercubic} and call $d+1$ the \textit{length} of $\psi$.\\
\end{defi}

\begin{remark}\label{rectremark1}~
\begin{enumerate}[(1)]
\item If $\psi$ is rectangular, the numbers $d_1,d_2,...,d_m$ are uniquely determined up to permutations, 
and thus $\mathcal L_\psi$ is well-defined.
\item Definition \ref{rectdef} depends only on the formal character $\psi|_\Liet$.
\item Geometrically, being rectangular (resp. hypercubic) means that $\Xi$ can be arranged 
in a rectangular (resp. hypercubic) shape in some coordinate system of $\Lambda\otimes\R$.
\item The trivial representation $(\Lieg,\tr)$ is hypercubic of length $1$.
\item A typical example of rectangular representation with $\{d_i+1:~1\leq i\leq m\}$ as the set of lengths is 
the irreducible representation (see Figures 1 and 2)
$$(A_1^m, \bigotimes_{1\leq i\leq m} S^{d_i}(\St)).$$ 
\item Two different rectangular representations can give the same set of lengths, e.g., $(A_1, S^2(\St))$ and $(A_1, \St\oplus \tr)$
both have set of lengths $\{3\}$.
\item If $(\Lieg_i,\psi_i)$ is rectangular with the set of lengths $\mathcal L_i$ for $i=1,2$, then the external tensor product 
$(\Lieg_1\times\Lieg_2,\psi_1\otimes\psi_2)$ is rectangular with the set of lengths $\mathcal L_{1}\coprod \mathcal L_{2}$.
\end{enumerate}
\end{remark}

\begin{tikzpicture}[x=0.75cm, y=0.75cm]
    \begin{scope}[local bounding box=leftpic]
        \draw[red, line width=0.5pt, ->, >=stealth] (-4.5,0) -- (4.5,0);
        \draw[red, line width=0.5pt, ->, >=stealth] (0,-3.5) -- (0,3.5);

        \foreach \x in {-3, -1, 1, 3} {
            \foreach \y in {-2, 0, 2} {
                \filldraw[black] (\x,\y) circle (2.5pt);
            }
        }
    \end{scope}

    \begin{scope}[xshift=8.5cm, x={(1cm,0cm)}, y={(0cm,1cm)}, z={(0.4cm,0.23cm)}]
        
        \draw[red, line width=0.5pt, ->, >=stealth] (-2.5,0,0) -- (2.5,0,0);
        \draw[red, line width=0.5pt, ->, >=stealth] (0,-2.5,0) -- (0,2.5,0);
        \draw[red, line width=0.5pt, ->, >=stealth] (0,0,-2.5) -- (0,0,2.5);

        \foreach \y in {-1, 1} {
            \foreach \z in {-1, 1} {
                \draw[gray!70, dashed, line width=0.8pt] (-1,\y,\z) -- (1,\y,\z);
            }
        }
        \foreach \x in {-1, 1} {
            \foreach \z in {-1, 1} {
                \draw[gray!70, dashed, line width=0.8pt] (\x,-1,\z) -- (\x,1,\z);
            }
        }
        \foreach \x in {-1, 1} {
            \foreach \y in {-1, 1} {
                \draw[gray!70, dashed, line width=0.8pt] (\x,\y,-1) -- (\x,\y,1);
            }
        }

        \foreach \x in {-1, 1} {
            \foreach \y in {-1, 1} {
                \foreach \z in {-1, 1} {
                    \filldraw[black] (\x,\y,\z) circle (2.5pt);
                }
            }
        }
    \end{scope}

    \node[below, text depth=0.5ex] at (0,-4) 
        {Figure 1. $(A_1 \times A_1, S^3(\St)\otimes S^2(\St))$};

    \node[below, text depth=0.5ex] at (11.5,-4) 
        {Figure 2. $(A_1^3, (\St)^{\otimes 3})$};

\end{tikzpicture}

\begin{defi}
A rectangular representation is said to be \emph{indecomposable} if it is not the external tensor product
of two rectangular representations. 
\end{defi}

Here is the list of faithful indecomposable hypercubic representations up to isomorphism.\medskip

\begin{center}
\begin{tabular}{|l|l|} \hline
  Hypercubic representation $\psi$  &  Set of lengths $\mathcal L_\psi$ \\ \hline
$(A_1, S^r(\mathrm{Std}))$ for $r\in\N$      &  $\{r+1\}$\\ \hline
  $(A_1, S^{r}(\mathrm{Std})\oplus S^{r-1}(\mathrm{Std}))$ for $r\in\N$\hspace{.1in} & $\{2r+1\}$ (see Figure 3)\hspace{.1in}\\ \hline
	$(B_2, \mathrm{Std}\oplus\mathrm{Spin})$  & $\{3,3\}$ (see Figure 4)\\ \hline
 $(B_m, \mathrm{Spin})$ for $m\geq 2$ & $\{2,2,...,2\}$ ($m$ elements)\\ \hline
 $(D_m, \mathrm{Spin})$ for $m\geq 2$ & $\{2,2,...,2\}$ ($m$ elements)\\ \hline
 $(D_4, \mathrm{Std}\oplus\mathrm{Spin}^+)$ & $\{2,2,2,2\}$\\ \hline
$(D_4, \mathrm{Std}\oplus\mathrm{Spin}^-)$  & $\{2,2,2,2\}$\\ \hline
\end{tabular}
\end{center}
\begin{center}
Table  $2$
\end{center}

\begin{tikzpicture}[x=0.75cm, y=0.75cm]

    \begin{scope}[local bounding box=leftpic]
        \draw[red, line width=0.5pt, ->, >=stealth] (-4.5,0) -- (4.5,0);

        \foreach \x in {-3, -1, 1, 3} {
            \filldraw[black] (\x,0) circle (2.5pt);
        }

        \foreach \x in {-2, 0, 2} {
            \filldraw[black, fill=white, line width=0.8pt] (\x,0) circle (2.5pt);
        }
    \end{scope}

    \begin{scope}[xshift=8.5cm]
        \draw[red, line width=0.5pt, ->, >=stealth] (-3.5,0) -- (3.5,0);
        \draw[red, line width=0.5pt, ->, >=stealth] (0,-3.5) -- (0,3.5);

        \filldraw[black] (0,0) circle (2.5pt);   
        \filldraw[black] (2,0) circle (2.5pt);   
        \filldraw[black] (-2,0) circle (2.5pt);  
        \filldraw[black] (0,2) circle (2.5pt);   
        \filldraw[black] (0,-2) circle (2.5pt);  

        \foreach \x in {-1, 1} {
            \foreach \y in {-1, 1} {
                \filldraw[black, fill=white, line width=0.8pt] (\x,\y) circle (2.5pt);
            }
        }
    \end{scope}

    \node[below, text depth=0.5ex] at (0,-4) 
        {Figure 3. $(A_1, S^3(\St)\oplus S^2(\St))$};

    \node[below, text depth=0.5ex] at (11.5,-4) 
        {Figure 4. $(B_2, \St \oplus \mathrm{Spin})$};

\end{tikzpicture}

\begin{remark}\label{rectremark2} Here are some remarks about the table.
\begin{enumerate}[(1)]
\item For $m \geq 2$, $(B_m, \mathrm{Spin})$ is irreducible of dimension $2^m$
and $(D_m, \mathrm{Spin})$ is the direct sum of two irreducible (half-spin) representations $\mathrm{Spin}^+$ and
$\mathrm{Spin}^-$ of dimension $2^{m-1}$.
\item The representations $(D_2, \mathrm{Spin})=(A_1 \times A_1, (\mathrm{Std} \otimes \mathbb{1}) \oplus (\mathbb{1}\otimes \mathrm{Std}))$ and 
$(D_3, \mathrm{Spin})=(A_3, \mathrm{Std}\oplus \mathrm{Std}^\vee)$ are of type $A$.
\item The outer automorphism $\mathrm{Out}(D_4)\simeq S_3$ acts faithfully on 
the last three representations of Table $2$ (when $m=4$).
\end{enumerate}
\end{remark}

We can now state the classification theorem for faithful rectangular representations.

\begin{thm}\cite[Theorem 1.1]{HL26}\label{class}
Let $\psi:\Lieg\to\End(V)$ be a faithful rectangular representation of a complex semisimple Lie algebra $\Lieg$.
 There exist a unique (up to permutation) decomposition $\Lieg=\prod_{1\leq i\leq k}\Lieg_i$ into semisimple factors 
and unique indecomposable hypercubic representations $(\Lieg_i,\psi_i)$ for all $1\leq i\leq k$
such that 
$$(\Lieg,\psi)=\bigotimes_{1\leq i\leq k}(\Lieg_i,\psi_i)$$
and each $(\Lieg_i,\psi_i)$ belongs to Table $2$.
\end{thm}

The following is immediate from Theorem \ref{class} and Table $2$.

\begin{cor}\cite[Corollary 1.4]{HL26}\label{classcor}
Let $\psi:\Lieg\to\End(V)$ be a faithful rectangular representation of a complex semisimple Lie algebra $\Lieg$
with $\mathcal L_\psi$ as the set of lengths.
\begin{enumerate}[(i)]
\item If $\mathcal L_\psi$ contains at most one $2$ and at most one $3$, then $\Lieg$ has only $A_1$-factors.
\item If every element of $\mathcal L_\psi$ is even, and $2$ appears at most once in $\mathcal L_\psi$, then 
the representation decomposes as an external tensor product
$$(\Lieg,\psi)=\bigotimes_{\ell\in \mathcal L_\psi}(A_1, S^{\ell-1}(\St))$$
and it is irreducible.
\end{enumerate}
\end{cor}

\subsection{Proof of Theorem \ref{main1}(iii)}
Since $(\bG_1,V_1)$ is of type $A_1$ and irreducible, 
the Lie algebra representation $(\mathrm{Lie}(\bG_1),V_1)$
is given by the rectangular 
$$(A_1^t, \bigotimes_{1\leq j\leq t} S^{d_j}(\St))$$
with set of lengths $\mathcal L:=\{d_j+1:~1\leq j\leq t\}$.
Since $(\bG_1,V_1)$ and $(\bH_1,W_1)$ have the same formal character by Theorem \ref{main1}(i), both
$(\mathrm{Lie}(\bG_1),V_1)$ and $(\mathrm{Lie}(\bH_1),W_1)$ are rectangular with the 
same set of lengths $\mathcal L$ (Remark \ref{rectremark1}(2)). 
Hence, Theorem \ref{main1}(iii) follows directly from Theorem \ref{class}.\qed

\section{Formal characters of self-dual irreducible representations of $A_2$}
The goal of this section is to establish Theorem \ref{main1}(iv).
The notation in $\mathsection\ref{2}$ remains in force.
By Theorem \ref{main1}(i),(ii), we may assume 
\begin{itemize}
\item $\Psi:=\Psi_{\bT}=G_2$;  
\item $(\bG,\C^n)$ is a self-dual faithful irreducible representation of $A_2$;
\item $V:=(\bG,\C^n)$ and $W:=(\bH,\C^n)$ are not weakly equivalent.
\end{itemize}

By Proposition \ref{shortfactor}(ii-d) and Proposition \ref{invroots}, we identify
\begin{itemize}
\item $A_2=\Phi_{\bG}=\Psi^\circ=G_2^\circ=A_2^S$;  
\item $\Phi_{\bH}$ (not equal to $A_2^S$) as one of the following rank $2$ root subsystems of $G_2$:
\begin{equation}\label{3case}
A_1^S + A_1^L,\hspace{.2in} A_2^L,\hspace{.2in} G_2.
\end{equation}
\end{itemize}

\begin{remark}\label{Fine}~
\begin{enumerate}[(1)]
\item Since the multiset $\Xi$ of weights (Definition \ref{notiondef}) is given, 
the representation $W$ is uniquely determined by the choice of subsystem $\Phi_\bH\subset G_2$.
\item Actually, there are three choices of $A_1^S + A_1^L$ in $G_2$. 
But since the Weyl group $W_{G_2}$ 
is transitive on them (resp. invariant on $\Xi$), considering one of them is enough.
\end{enumerate}
\end{remark}

\subsection{Geometry of $\Hex_r$}
For $\ast\in\{S,L\}$, let $w_1^\ast$ and $w_2^\ast$ be the fundamental weights of $A_2^\ast$ subject to some Weyl chamber.
For any $(a,b)\in\Z^2_{\geq 0}$, denote by $V_{a,b}^\ast$ the irreducible representation of $A_2^\ast$ of 
highest weight $aw_1^\ast+ bw_2^\ast$. We state a fact about self-dual representations.

\begin{prop}\label{sdrepn}
The dual of the irreducible representation $V_{a,b}^S$ (of $A_2^S$) is $V_{b,a}^S$.
In particular,  $V_{a,b}^S$ 
is self-dual if and only if $a=b$.
Moreover, the dimension of $V_{r,r}^S$ is $(r+1)^3$.
\end{prop}

 Note that $V_{1,1}^S$ (resp. $V_{0,0}^S$) is the adjoint (resp. trivial) representation.

\begin{defi}
Fix $w_1^S$ and $w_2^S$ as the fundamental weights of $A_2^S$ subject to some Weyl chamber.
Denote by $\Hex_r$ the multiset of weights of the faithful self-dual 
irreducible representation $(A_2^S, V^S_{r,r})$.
\end{defi}

\begin{figure}[htbp]
\centering
\makebox[\textwidth][c]{
\begin{tikzpicture}[
    x={(1.944cm,0cm)}, 
    y={(60:1.944cm)},
    baseline={(0,0)} 
]
    \draw[purple, thick] (4,0) -- (0,4) -- (-4,4) -- (-4,0) -- (0,-4) -- (4,-4) -- cycle;
    
    \fill[purple] (4,0) circle (2.5pt) node[right, scale=1.1, purple] {$\mathbf{1}$};
    \fill[purple] (0,4) circle (2.5pt) node[below left, scale=1.1, purple] {$\mathbf{1}$}; 
    \fill[purple] (-4,4) circle (2.5pt) node[below right, scale=1.1, purple] {$\mathbf{1}$}; 
    \fill[purple] (-4,0) circle (2.5pt) node[left, scale=1.1, purple] {$\mathbf{1}$};
    \fill[purple] (0,-4) circle (2.5pt) node[below, scale=1.1, purple] {$\mathbf{1}$};
    \fill[purple] (4,-4) circle (2.5pt) node[below right, scale=1.1, purple] {$\mathbf{1}$};
    
    \fill[purple] (3,1) circle (2.5pt) node[above right, scale=1.1, purple] {$\mathbf{1}$};
    \fill[purple] (2,2) circle (2.5pt) node[above right, scale=1.1, purple] {$\mathbf{1}$};
    \fill[purple] (1,3) circle (2.5pt) node[above right, scale=1.1, purple] {$\mathbf{1}$};
    
    \fill[purple] (-1,4) circle (2.5pt) node[below, scale=1.1, purple] {$\mathbf{1}$}; 
    \fill[purple] (-2,4) circle (2.5pt) node[below, scale=1.1, purple] {$\mathbf{1}$}; 
    \fill[purple] (-3,4) circle (2.5pt) node[below, scale=1.1, purple] {$\mathbf{1}$}; 
    
    \fill[purple] (-4,3) circle (2.5pt) node[left, scale=1.1, purple] {$\mathbf{1}$};
    \fill[purple] (-4,2) circle (2.5pt) node[left, scale=1.1, purple] {$\mathbf{1}$};
    \fill[purple] (-4,1) circle (2.5pt) node[left, scale=1.1, purple] {$\mathbf{1}$};
    
    \fill[purple] (-3,-1) circle (2.5pt) node[below left, scale=1.1, purple] {$\mathbf{1}$};
    \fill[purple] (-2,-2) circle (2.5pt) node[below left, scale=1.1, purple] {$\mathbf{1}$};
    \fill[purple] (-1,-3) circle (2.5pt) node[below left, scale=1.1, purple] {$\mathbf{1}$};
    
    \fill[purple] (1,-4) circle (2.5pt) node[below right, scale=1.1, purple] {$\mathbf{1}$};
    \fill[purple] (2,-4) circle (2.5pt) node[below right, scale=1.1, purple] {$\mathbf{1}$};
    \fill[purple] (3,-4) circle (2.5pt) node[below right, scale=1.1, purple] {$\mathbf{1}$};
    
    \fill[purple] (4,-3) circle (2.5pt) node[right, scale=1.1, purple] {$\mathbf{1}$};
    \fill[purple] (4,-2) circle (2.5pt) node[right, scale=1.1, purple] {$\mathbf{1}$};
    \fill[purple] (4,-1) circle (2.5pt) node[right, scale=1.1, purple] {$\mathbf{1}$};

    \node[above, xshift=-6pt,  yshift=5pt, black, scale=0.88] at (-4,4) {$\bm{4\omega_2^L}$};             
    \node[above, xshift=-6pt,  yshift=5pt, black, scale=0.88] at (-3,4) {$\bm{\omega_1^L + 3\omega_2^L}$}; 
    \node[above,               yshift=5pt, black, scale=0.88] at (-2,4) {$\bm{2(\omega_1^L + \omega_2^L)}$};
    \node[above, xshift=6pt,   yshift=5pt, black, scale=0.88] at (-1,4) {$\bm{3\omega_1^L + \omega_2^L}$};  
    \node[above, xshift=34pt,  yshift=5pt, black, scale=0.88] at (0,4)  {$\bm{4\omega_1^L=4(\omega_1^S+\omega_2^S)}$};

    \draw[teal, thick] (3,0) -- (0,3) -- (-3,3) -- (-3,0) -- (0,-3) -- (3,-3) -- cycle;
    
    \fill[teal] (3,0) circle (2.5pt) node[right, scale=1.1, teal] {$\mathbf{2}$};
    \fill[teal] (0,3) circle (2.5pt) node[above, scale=1.1, teal] {$\mathbf{2}$};
    \fill[teal] (-3,3) circle (2.5pt) node[above left, scale=1.1, teal] {$\mathbf{2}$};
    \fill[teal] (-3,0) circle (2.5pt) node[left, scale=1.1, teal] {$\mathbf{2}$};
    \fill[teal] (0,-3) circle (2.5pt) node[below, scale=1.1, teal] {$\mathbf{2}$};
    \fill[teal] (3,-3) circle (2.5pt) node[below right, scale=1.1, teal] {$\mathbf{2}$};
    
    \fill[teal] (2,1) circle (2.5pt) node[above right, scale=1.1, teal] {$\mathbf{2}$};
    \fill[teal] (1,2) circle (2.5pt) node[above right, scale=1.1, teal] {$\mathbf{2}$};
    \fill[teal] (-1,3) circle (2.5pt) node[above left, scale=1.1, teal] {$\mathbf{2}$};
    \fill[teal] (-2,3) circle (2.5pt) node[above left, scale=1.1, teal] {$\mathbf{2}$};
    \fill[teal] (-3,2) circle (2.5pt) node[left, scale=1.1, teal] {$\mathbf{2}$};
    \fill[teal] (-3,1) circle (2.5pt) node[left, scale=1.1, teal] {$\mathbf{2}$};
    \fill[teal] (-2,-1) circle (2.5pt) node[below left, scale=1.1, teal] {$\mathbf{2}$};
    \fill[teal] (-1,-2) circle (2.5pt) node[below left, scale=1.1, teal] {$\mathbf{2}$};
    \fill[teal] (1,-3) circle (2.5pt) node[below right, scale=1.1, teal] {$\mathbf{2}$};
    \fill[teal] (2,-3) circle (2.5pt) node[below right, scale=1.1, teal] {$\mathbf{2}$};
    \fill[teal] (3,-2) circle (2.5pt) node[right, scale=1.1, teal] {$\mathbf{2}$};
    \fill[teal] (3,-1) circle (2.5pt) node[right, scale=1.1, teal] {$\mathbf{2}$};

    \draw[orange, thick] (2,0) -- (0,2) -- (-2,2) -- (-2,0) -- (0,-2) -- (2,-2) -- cycle;
    
    \fill[orange] (2,0) circle (2.5pt) node[right, scale=1.1, orange] {$\mathbf{3}$};
    \fill[orange] (0,2) circle (2.5pt) node[above, scale=1.1, orange] {$\mathbf{3}$};
    \fill[orange] (-2,2) circle (2.5pt) node[above left, scale=1.1, orange] {$\mathbf{3}$};
    \fill[orange] (-2,0) circle (2.5pt) node[left, scale=1.1, orange] {$\mathbf{3}$};
    \fill[orange] (0,-2) circle (2.5pt) node[below, scale=1.1, orange] {$\mathbf{3}$};
    \fill[orange] (2,-2) circle (2.5pt) node[below right, scale=1.1, orange] {$\mathbf{3}$};
    
    \fill[orange] (1,1) circle (2.5pt) node[above right, scale=1.1, orange] {$\mathbf{3}$};
    \fill[orange] (-1,2) circle (2.5pt) node[above left, scale=1.1, orange] {$\mathbf{3}$};
    \fill[orange] (-2,1) circle (2.5pt) node[left, scale=1.1, orange] {$\mathbf{3}$};
    \fill[orange] (-1,-1) circle (2.5pt) node[below left, scale=1.1, orange] {$\mathbf{3}$};
    \fill[orange] (1,-2) circle (2.5pt) node[below right, scale=1.1, orange] {$\mathbf{3}$};
    \fill[orange] (2,-1) circle (2.5pt) node[right, scale=1.1, orange] {$\mathbf{3}$};

    \draw[violet, thick] (1,0) -- (0,1) -- (-1,1) -- (-1,0) -- (0,-1) -- (1,-1) -- cycle;
    
    \fill[violet] (1,0) circle (2.5pt) node[above right, scale=1.1, violet] {$\mathbf{4}$}; 
    \fill[violet] (0,1) circle (2.5pt) node[below left, scale=1.1, violet] {$\mathbf{4}$}; 
    \fill[violet] (-1,1) circle (2.5pt) node[below right, scale=1.1, violet] {$\mathbf{4}$}; 
    \fill[violet] (-1,0) circle (2.5pt) node[below left, scale=1.1, violet] {$\mathbf{4}$};
    \fill[violet] (0,-1) circle (2.5pt) node[below, scale=1.1, violet] {$\mathbf{4}$};
    \fill[violet] (1,-1) circle (2.5pt) node[below right, scale=1.1, violet] {$\mathbf{4}$};

    \draw[->, >=stealth, thick, red] (0,0) -- (1,0);
    \draw[->, >=stealth, thick, red] (0,0) -- (0,1);
    \draw[->, >=stealth, thick, red] (0,0) -- (-1,1);
    \draw[->, >=stealth, thick, red] (0,0) -- (-1,0);
    \draw[->, >=stealth, thick, red] (0,0) -- (0,-1);
    \draw[->, >=stealth, thick, red] (0,0) -- (1,-1);
    
    \draw[->, >=stealth, thick, blue] (0,0) -- (2,-1);
    \draw[->, >=stealth, thick, blue] (0,0) -- (1,1); 
    \draw[->, >=stealth, thick, blue] (0,0) -- (-1,2);
    \draw[->, >=stealth, thick, blue] (0,0) -- (-2,1);
    \draw[->, >=stealth, thick, blue] (0,0) -- (-1,-1);
    \draw[->, >=stealth, thick, blue] (0,0) -- (1,-2);

    \node[above left, xshift=-2pt, yshift=2pt, black, scale=0.88] at (-1,1) {$\bm{\omega_2^L}$};

    \node[above, anchor=base, xshift=-14pt, yshift=1.944cm, black, scale=0.88] at (1,0) {$\bm{\omega_1^L = \omega_1^S + \omega_2^S}$};

    \fill[black] (0,0) circle (3pt) node[below right, scale=1.1, black] {$\mathbf{5}$};

\end{tikzpicture}
}
\smallskip
\begin{center}
Figure 5. The weights $\Hex_4$ of the $125$-dimensional irreducible representation $(A_2^S,V^S_{4,4})$
\end{center}
\end{figure}

By \cite[$\mathsection13.2$]{FH91}, the weights in $\Hex_r$
lie on the sides of $(r+1)$ concentric regular hexagons
\begin{equation}\label{hexagons}
H_0\subset H_1\subset \cdots\cdots\subset H_{r-1}\subset H_r
\end{equation} 
in a nice way such that the multiplicity of any weight on a side of the hexagon 
$H_j$ is $r-j+1$,
where $H_0$ is just the origin.
Figure 5 shows this hexagonal pattern of $\Hex_4$ (with multiplicities) inside $\mathrm{Span}_\R\Psi=\R^2$, where
\begin{itemize}
\item $\Psi=G_2$ consists of the twelve arrows (blue and red);
\item $A_2^L$ consists of the blue arrows;
\item $A_2^S$ consists of the red arrows;
\item $A_1^S+A_1^L$ consists of the red horizontal and blue vertical arrows;
\item $w_1^L$ and $w_2^L$ are the fundamental weights of $A_2^L$; 
\item $w_1^S=\frac{2w_1^L-w_2^L}{3}$ and $w_2^S=\frac{w_1^L+w_2^L}{3}$  are the fundamental weights of $A_2^S$;
\item the hexagon $H_j$ contains  $jw_1^L$ and $jw_2^L$ as vertices.
\end{itemize}

\subsection{Proof of Theorem \ref{main1}(iv)}
Since $(\bG,V)=(A_2^S, V^S_{r,r})$ for some $r\in\N$ by Proposition \ref{sdrepn}, we obtain 
$\Xi=\Hex_r.$
We consider the three cases \eqref{3case} for $\Phi_\bH$.
Figure 5 is important for understanding the arguments below.

\subsubsection{Case $\Phi_{\bH}=A_1^S+A_1^L$}
Take $\frac{w_1^L-w_2^L}{2}$ and $\frac{w_1^L+w_2^L}{2}$ as
the fundamental weights of $A_1^S+A_1^L$ (see Figure 5).
One can check, by induction on $r\in\N$, that the weights of 
\begin{equation}\label{repn1}
(A_1^S\times A_1^L, \bigoplus_{j=0}^{r}[S^j(\mathrm{Std})\otimes S^j(\mathrm{Std})]
\oplus\bigoplus_{j=0}^{r-1}[(S^{2r-j}(\mathrm{Std})\otimes S^j(\mathrm{Std})])
\end{equation}
in Theorem \ref{main1}(iv-a) are given by $\Hex_r$.
The formula \eqref{repn1} is obtained by the following two observations.
\begin{itemize}
\item According to the hexagonal pattern of $\Hex_r$, 
the weights (each of multiplicity $1$) of the virtual representation 
$(A_2^S, V_{r+1,r+1}^S-V_{r,r}^S)$ coincide with 
the weights lying on the hexagon $H_{r+1}$. 
Denote this collection of weights by $\Hex_{r+1}-\Hex_r$.
\item Since every weight in $\Hex_{r+1}-\Hex_r$ is $a(\frac{w_1^L-w_2^L}{2})+b(\frac{w_1^L+w_2^L}{2})$ for some $(a,b)\in\Z^2$,
the set $\Hex_{r+1}-\Hex_r$ can be partitioned, with respect to the $b$-coordinate, 
as the union of the weights of some virtual representations of $A_1^S\times A_1^L$.
For instance, $\Hex_{3}-\Hex_2$ is given by 
$$[S^6(\St)\otimes\tr] + [S^5(\St)\otimes\St] + [S^4(\St)\otimes (S^2(\St)-\tr)]+[S^3(\St)\otimes (S^3(\St)-\St)].$$
\end{itemize}
\medskip

\subsubsection{Case $\Phi_{\bH}=A_2^L$}
Recall  $(V^L_{a,b})^\vee=V^L_{b,a}$ by Proposition \ref{sdrepn} and for $r\in\Z_{\geq 0}$:
\begin{itemize}
\item $V^L_{r,0}$ is the $r$th symmetric power of the standard representation;
\item $V^L_{1,1}$ is the adjoint representation;
\item $V^L_{2,1}=\Lambda^2(S^2(\mathrm{Std}))$ \cite[Exercise 13.21]{FH91}.
\end{itemize}
According to the description of the weights of $V_{a,b}^L$ in \cite[$\mathsection13.2$]{FH91}, one checks directly that 
\begin{itemize}
\item $\Hex_1$ coincides with the weights of $V^L_{1,0}\oplus V^L_{0,1}\oplus (V^L_{0,0})^{\oplus 2}$;
\item $\Hex_2$ coincides with the weights of  $V^L_{2,0}\oplus V^L_{0,2}\oplus V^L_{1,1}\oplus V^L_{1,0}\oplus V^L_{0,1}\oplus V^L_{0,0}$;
\item $\Hex_3$ coincides with the weights of  $V^L_{3,0}\oplus V^L_{0,3}\oplus V^L_{2,1}\oplus V^L_{1,2}\oplus V^L_{2,0}\oplus V^L_{0,2}\oplus 
(V^L_{0,0})^{\oplus 2}$.
\end{itemize}
These give Theorem \ref{main1}(iv-b,c,d).
It remains to show that $\Hex_r$ for $r\geq 4$ does not give the weights of any representation $(A_2^L,W)$ (Corollary \ref{done}).

\begin{prop}\label{piece}
If the weights of $(A_2^L,W)$ are given by $\Hex_r$ for some $r\geq 2$, then
$$(V^L_{r-1,0}\oplus V^L_{0,r-1})\oplus\bigoplus_{a+b=r} V_{a,b}^L$$
is a subrepresentation of $W$.
\end{prop}

\begin{proof}
By the pattern of $\Hex_r$, the weight $aw_1^L+bw_2^L\in\Hex_r$ is a highest weight of $(A_2^L,W)$
whenever $a,b\in\Z_{\geq 0}$ satisfy $a+b=r$.
Hence, $\bigoplus_{a+b=r} V_{a,b}^L$ is a subrepresentation of $W$.
Since the weights 
$$(r-1)w_1^L, (r-1)w_2^L\in \Hex_r\cap H_{r-1}$$ 
have multiplicity $2$ (where $H_{r-1}$ is the hexagon in \eqref{hexagons}), 
it follows from \cite[$\mathsection13.2$]{FH91}
that $V^L_{r-1,0}\oplus V^L_{0,r-1}$ must be a subrepresentation of $W$ if $r\geq 2$. 
For instance, among the five representations   
$$V_{4,0}^L, V_{3,1}^L,V_{2,2}^L,V_{1,3}^L,V_{0,4}^L$$
in Figure 5 for $r=4$, only $V_{2,2}^L$ admits $3w_1^L$ as a weight (with multiplicity $1$) by subtracting a
positive root  from its highest weight. Thus, $V_{3,0}^L$ must be a summand of $W$.
\end{proof}

\begin{cor}\label{done}
If the weights of $(A_2^L,W)$ are given by $\Hex_r$, then $r\leq 3$.
\end{cor}

\begin{proof}
Suppose $\Hex_r$ gives the weights of $W$ with $r\geq 4$. Consider the multiplicity $3$ weight 
$$v:=(r-3)w_1^L+w_2^L\in \Hex_r\cap H_{r-2}.$$
When $r=4$, Proposition \ref{piece} implies that $V_{3,0}^L\oplus V_{2,2}^L\oplus V_{0,3}^L$
is a subrepresentation of $W$ and it follows from \cite[$\mathsection13.2$]{FH91} that $v=w_1^L+w_2^L$ is of 
\begin{itemize}
\item multiplicity $1$ in $V_{3,0}^L$,
\item multiplicity $2$ in $V_{2,2}^L$,
\item and multiplicity $1$ in $V_{0,3}^L$.
\end{itemize}
When $r\geq 5$, Proposition \ref{piece} implies that $V_{r-1,0}^L\oplus V_{r-2,2}^L\oplus V_{r-5,5}^L$
is a subrepresentation of $W$ and it follows from \cite[$\mathsection13.2$]{FH91} that $v=(r-3)w_1^L+w_2^L$ is of 
\begin{itemize}
\item multiplicity $1$ in $V_{r-1,0}^L$,
\item multiplicity $2$ in $V_{r-2,2}^L$,
\item and multiplicity $1$ in $V_{r-5,5}^L$.
\end{itemize}
Therefore, $v$ is a weight of $W$ of multiplicity at least $4$ when $r\geq 4$, but this contradicts the multiplicity $3$ condition.
\end{proof}
\medskip

\subsubsection{Case $\Phi_{\bH}=G_2$}
Take $w_1^L$ and $w_1^L+w_2^L$ as the fundamental weights of $G_2$ (see Figure 5). It is known that 
the representation of $G_2$ in Theorem \ref{main1}(iv-e) (resp. Theorem \ref{main1}(iv-f))
has weights given by $\Hex_1$ (resp. $\Hex_2$ \cite[Theorem 4(c)]{LP90}).
We are done by the following.

\begin{prop}\label{doneG}
If the weights of $(G_2,W)$ are given by $\Hex_r$, then $r\leq 2$.
\end{prop}

\begin{proof}
The irreducible representation of $G_2$ of highest weight $rw_1^L\in\Hex_r$
has dimension
$$\frac{(r+1)(r+2)(r+3)(r+4)(2r+5)}{120}$$
(see \cite[$\mathsection24.2$]{FH91}), which is greater than $(r+1)^3=\dim V_{r,r}^S$ (Proposition \ref{sdrepn}) when $r\geq 3$.
Hence, $\Hex_r$ cannot give the weights of $W$ when $r\geq 3$.
\end{proof}


\section{Formal characters of self-dual irreducible representations of $A_3$}
The goal of this section is to establish Theorem \ref{main1}(v).
The notation in $\mathsection\ref{2}$ remains in force.
By Theorem \ref{main1}(i),(ii), we may assume 
\begin{itemize}
\item $\Psi:=\Psi_{\bT}=C_3$;  
\item $(\bG,\C^n)$ is a self-dual faithful irreducible representation of $A_3$;
\item $V:=(\bG,\C^n)$ and $W:=(\bH,\C^n)$ are not weakly equivalent.
\end{itemize}

By Proposition \ref{shortfactor}(ii-d) and Proposition \ref{invroots}, we identify
\begin{itemize}
\item $A_3=\Phi_{\bG}=\Psi^\circ=C_3^\circ=D_3$;  
\item $\Phi_{\bH}$ (not equal to $D_3$) as one of the following rank $3$ root subsystems of $C_3$:
\begin{align}\label{4case}
\begin{split}
C_3,\hspace{.2in} A_1^L+B_2, \hspace{.2in} A_1^L + A_1^L+ A_1^L,\hspace{.2in} A_1^L + A_1^S+ A_1^S.
\end{split}
\end{align}
\end{itemize}

Again, the representation $W$ is uniquely determined by the choice of $\Phi_\bH$ in \eqref{4case} (see Remark \ref{Fine}).

\begin{figure}[htbp]
    \centering

    \includegraphics[width=0.8\textwidth]{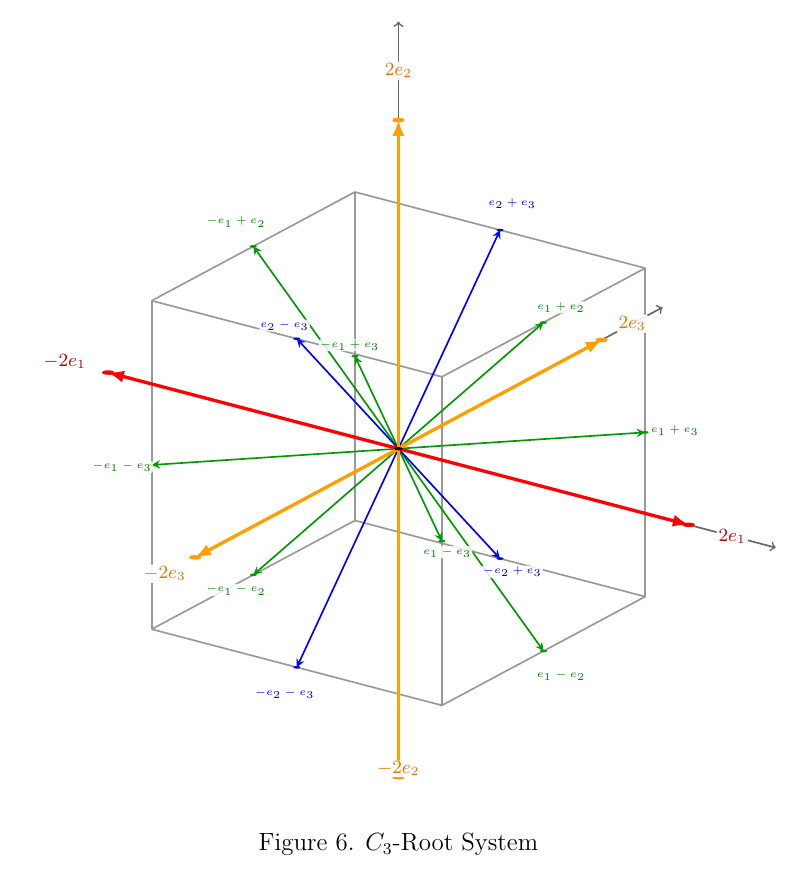}

    \label{fig:c3_root}
\end{figure}

\begin{defi}\label{color}
We fix the above proper rank $3$ root subsystems of $C_3$ in Figure 6 as follows:
\begin{itemize}
\item $A_3=D_3$ consists of green and blue arrows;
\item $A_1^L+B_2$ consists of red and orange and blue arrows;
\item $A_1^L + A_1^L+ A_1^L$ consists of red and orange arrows;
\item $A_1^L + A_1^S+ A_1^S$ consists of red and blue arrows.
\end{itemize}
\end{defi}

\subsection{Self-dual representations of $\SO_{6,\C}$}
We would like to parametrize self-dual irreducible representations of $A_3$ and study their weights.

\subsubsection{}
Consider the universal cover $\SL_{4,\C}$ of $\bG$ (of type $A_3$) and note that
$\SL_{4,\C}/\{\pm I\}\simeq \SO_{6,\C}$.
The set  of roots of $\SL_{4,\C}$, denoted $\Phi$, is given by the blue and green arrows in Figure 6,
where the total space $\R^3$ is equipped with the
standard Euclidean inner product $\left\langle ~,~\right\rangle$ (induced by the Killing form) so that 
the Weyl group $W_{A_3}$ (or $W_{C_3}$) is an isometry group of the unit cube in Figure 6.
We take the following as positive roots:
\begin{equation}\label{+root}
\Phi^+:=\{e_2+e_3,~ e_2-e_3,~ e_1+e_2,~ e_1+e_3,~ e_1-e_3,~ e_1-e_2\}.
\end{equation}
Then the Weyl vector is 
\begin{equation}\label{Weylvec}
\rho:=\frac{\sum_{\alpha\in\Phi^+}\alpha}{2}=2e_1+e_2=(2,1,0)
\end{equation}
and the dominant Weyl chamber $\mathscr W$ is the convex hull in $\R^3$ 
of the three (positive) lines 
$\R_{\geq0}(e_1+e_2+e_3),~ \R_{\geq0}(e_1+e_2-e_3),~\R_{\geq0}e_1$
or equivalently, the simplicial cone
\begin{equation}\label{chamber}
\mathscr W=\{(a,b,c)\in\R^3:~ a\geq b\geq |c|\}.
\end{equation}
The three fundamental weights of $\SL_{4,\C}$ are then 
\begin{equation*}\label{fundw}
f_1:=\frac{(e_1+e_2+e_3)}{2},~ f_2:=\frac{(e_1+e_2-e_3)}{2},~f_3:=e_1,
\end{equation*}
which correspond to the three irreducible representations:
$$(\SL_{4,\C},\St), ~(\SL_{4,\C},\St^\vee), ~(\SL_{4,\C},\Lambda^2(\St)),$$
where the image of the last one is $(\SO_{6,\C},\St)$. 

An irreducible representation $U$ of $\SL_{4,\C}$ is identified with 
a triple $(m_1,m_2,m_3)\in\Z_{\geq 0}^3$ such that $m_1f_1+m_2f_2+m_3f_3\in \mathscr W$ 
is its highest weight.
Since the dual $U^\vee$ is identified to the triple $(m_2,m_1,m_3)$ and $U$ factors through $\SO_{6,\C}$ if and only if $m_1+m_2$ is even,
the following statements hold.

\begin{prop}\label{SO6fact}~
\begin{enumerate}[(i)]
\item Every self-dual irreducible representation of $\SL_{4,\C}$ factors through $\SO_{6,\C}$.
\item The set of dominant weights of $\SO_{6,\C}$ with respect to the dominant chamber $\mathscr W$ is
$$\mathscr W(\Z):=\{(a,b,c)\in\Z^3:~ a\geq b\geq |c|\}\subset \mathscr W.$$
In particular, the weight lattice of $\SO_{6,\C}$ is exactly $\Z^3\subset\R^3$.
\item Let $U$ be an irreducible representation of $\SO_{6,\C}$ of highest weight $(a,b,c)\in \mathscr W(\Z)$.
Then $U^\vee$ is of highest weight $(a,b,-c)$. In particular, $U$ is self-dual if and only if $c=0$.
\end{enumerate}
\end{prop}

\begin{defi}\label{SO6def}
For any dominant weight $(a,b,c)\in \mathscr W(\Z)$, denote by $U_{a,b,c}$ the
corresponding irreducible representation of $\SO_{6,\C}$
and by $\Xi_{a,b,c}$ the multiset of weights of $U_{a,b,c}$.
\end{defi}

One sees that $U_{1,0,0}$ is the standard representation $(\SO_{6,\C}, \St)$ and
$U_{1,1,0}$ is the adjoint representation, which is also $(\SO_{6,\C},\Lambda^2(\St))$.
We collect some useful facts about the self-dual irreducible representation $U_{a,b,0}$.

\begin{prop}\label{Uab0fact} Let $v:=(a,b,0)$ be a dominant weight.
\begin{enumerate}[(i)]
\item The orbit of $v$ under $W_{A_3}$ is the set
\begin{equation}\label{orbit}
\{(\pm a,\pm b,0),~(\pm a,0,\pm b),~(\pm b,\pm a,0),~(\pm b,0,\pm a), (0,\pm a,\pm b),~(0,\pm b,\pm a)\}.
\end{equation}
\item The dimension of $U_{a,b,0}$ is $\frac{(a+2)^2(b+1)^2(a+b+3)(a-b+1)}{12}$.
\item The multiset of weights $\Xi_{a,b,0}$ is invariant under $W_{C_3}$ in Figure 6.
\item If $(n_1,n_2,n_3)\in\Xi_{a,b,0}$, then $|n_1|\leq a$.
\item
The intersection of $\Xi_{a,b,0}$ and the plane $\{(x,y,z)\in\R^3:~x=a\}$, as a set, is 
\begin{equation}\label{Square}
\{(a,y,z)\in\Z^3: ~|y|+|z|\leq b~\text{and}~(y+z)\equiv b~(\text{mod}~ 2)\}.
\end{equation}
\item Each weight of $U_{a,b,0}$ in (v) is of multiplicity one.
\end{enumerate}
\end{prop}

\begin{center}
\begin{tikzpicture}[
    x={(-0.50cm,-0.22cm)}, 
    y={(0.866cm,0.00cm)}, 
    z={(0.00cm,0.95cm)},
    scale=2.5, 
    front edge/.style={thick, draw=black, join=round},
    back edge/.style={dashed, thin, draw=gray, opacity=0.7},
    dot/.style={circle, fill=black, inner sep=0pt, minimum size=3.75pt}
]

    \def\a{1.5}
    \def\b{0.6}

    \coordinate (V_pa_pb_z) at ( \a,  \b,  0);
    \coordinate (V_pa_mb_z) at ( \a, -\b,  0);
    \coordinate (V_ma_pb_z) at (-\a,  \b,  0);
    \coordinate (V_ma_mb_z) at (-\a, -\b,  0);

    \coordinate (V_pa_z_pb) at ( \a,  0,  \b);
    \coordinate (V_pa_z_mb) at ( \a,  0, -\b);
    \coordinate (V_ma_z_pb) at (-\a,  0,  \b);
    \coordinate (V_ma_z_mb) at (-\a,  0, -\b);

    \coordinate (V_pb_pa_z) at ( \b,  \a,  0);
    \coordinate (V_pb_ma_z) at ( \b, -\a,  0);
    \coordinate (V_mb_pa_z) at (-\b,  \a,  0);
    \coordinate (V_mb_ma_z) at (-\b, -\a,  0);

    \coordinate (V_pb_z_pa) at ( \b,  0,  \a);
    \coordinate (V_pb_z_ma) at ( \b,  0, -\a);
    \coordinate (V_mb_z_pa) at (-\b,  0,  \a);
    \coordinate (V_mb_z_ma) at (-\b,  0, -\a);

    \coordinate (V_z_pa_pb) at ( 0,  \a,  \b);
    \coordinate (V_z_pa_mb) at ( 0,  \a, -\b);
    \coordinate (V_z_ma_pb) at ( 0, -\a,  \b);
    \coordinate (V_z_ma_mb) at ( 0, -\a, -\b);

    \coordinate (V_z_pb_pa) at ( 0,  \b,  \a);
    \coordinate (V_z_pb_ma) at ( 0,  \b, -\a);
    \coordinate (V_z_mb_pa) at ( 0, -\b,  \a);
    \coordinate (V_z_mb_ma) at ( 0, -\b, -\a);

    \draw[back edge] (V_ma_mb_z) -- (V_ma_z_mb);
    \draw[back edge] (V_ma_z_pb) -- (V_ma_pb_z);
    
    \draw[back edge] (V_z_ma_pb) -- (V_pb_ma_z) -- (V_z_ma_pb) -- (V_mb_ma_z) -- cycle;
    
    \draw[back edge] (V_pb_z_ma) -- (V_z_pb_ma) -- (V_mb_z_ma) -- (V_z_mb_ma);
    
    \draw[back edge] (V_z_pa_pb) -- (V_mb_pa_z) -- (V_ma_pb_z) -- (V_ma_z_pb) -- (V_mb_z_pa) -- (V_z_pb_pa) -- cycle;
    \draw[back edge] (V_z_pa_mb) -- (V_mb_pa_z) -- (V_ma_pb_z); 
    
    \draw[back edge] (V_ma_pb_z) -- (V_ma_z_mb) -- (V_mb_z_ma); 
    
    \draw[back edge] (V_z_ma_pb) -- (V_mb_ma_z) -- (V_ma_mb_z) -- (V_ma_z_pb) -- (V_mb_z_pa) -- (V_z_mb_pa) -- cycle;
    \draw[back edge] (V_z_ma_mb) -- (V_mb_ma_z) -- (V_ma_mb_z) -- (V_ma_z_mb) -- (V_mb_z_ma);

    \draw[front edge] (V_pa_z_pb) -- (V_pa_pb_z) -- (V_pa_z_mb) -- (V_pa_mb_z) -- cycle;
    \draw[front edge] (V_z_pa_pb) -- (V_pb_pa_z) -- (V_z_pa_mb) -- (V_mb_pa_z) -- cycle;
    \draw[front edge] (V_z_pb_pa) -- (V_pb_z_pa) -- (V_z_mb_pa) -- (V_mb_z_pa) -- cycle;
    
    \draw[front edge] (V_z_pa_pb) -- (V_pb_pa_z) -- (V_pa_pb_z) -- (V_pa_z_pb) -- (V_pb_z_pa) -- (V_z_pb_pa) -- cycle;
    \draw[front edge] (V_z_pa_mb) -- (V_pb_pa_z) -- (V_pa_pb_z) -- (V_pa_z_mb) -- (V_pb_z_ma) -- (V_z_pb_ma) -- cycle;
    \draw[front edge] (V_z_ma_pb) -- (V_pb_ma_z) -- (V_pa_mb_z) -- (V_pa_z_pb) -- (V_pb_z_pa) -- (V_z_mb_pa) -- cycle;
    \draw[front edge] (V_z_ma_mb) -- (V_pb_ma_z) -- (V_pa_mb_z) -- (V_pa_z_mb) -- (V_pb_z_ma) -- (V_z_mb_ma) -- cycle;

    \foreach \i in {0,1,2,3,4} {
        \foreach \j in {0,1,2,3,4} {
            \pgfmathsetmacro{\u}{\i / 4}
            \pgfmathsetmacro{\v}{\j / 4}
            \pgfmathsetmacro{\posY}{(1-\u)*(1-\v)*(0) + \u*(1-\v)*(\b) + \u*\v*(0) + (1-\u)*\v*(-\b)}
            \pgfmathsetmacro{\posZ}{(1-\u)*(1-\v)*(\b) + \u*(1-\v)*(0) + \u*\v*(-\b) + (1-\u)*\v*(0)}
            \node[dot] at (\a, \posY, \posZ) {};
        }
    }

\end{tikzpicture}
   \vspace{0.15in}
    
		\begin{center}
		{Figure 7. The convex hull of \eqref{orbit} and the weights \eqref{Square} when $a>b=4$}
		\end{center}
\end{center}

\begin{proof}
The first assertion is obtained by elementary computations,
the second follows from \cite[Eqt. (24.41)]{FH91}, and
the third follows since $U_{a,b,0}$ is self-dual and
$W_{C_3}$ is generated by $W_{A_3}$ and the inversion $(x,y,z)\mapsto (-x,-y,-z)$.

Since \cite[$\mathsection14.1$]{FH91} asserts that $\Xi_{a,b,0}$ (as a set) is exactly given by the intersection of 
$v+\Z\Phi$ (the weights congruent to $v$ modulo the root lattice) and
the convex hull in $\R^3$ of 
the $W_{A_3}$-orbit of $v$, we obtain (iv) and (v) by using (i) and \eqref{+root}.

Suppose $w$ is a weight in \eqref{Square}. 
Kostant's multiplicity formula (\cite[Proposition 25.21]{FH91})
states that the multiplicity of $w$ in $\Xi_{a,b,0}$ is given by
\begin{equation}\label{Kostant}
\sum_{\sigma\in W_{A_3}}(-1)^{\mathrm{sgn}(\sigma)}P(\sigma(v+\rho)-(w+\rho)),
\end{equation}
where $\rho$ is the Weyl vector \eqref{Weylvec} and the function $P(\mu)$ counts the number of ways to write $\mu\in\Z^3$ 
as a sum of positive roots. Without loss of generality, we 
assume $w$ is dominant. 
When $\sigma$ is trivial, 
$P(\sigma(v+\rho)-(w+\rho))=P(v-w)=1$  because $v-w=(0,y,z)$ 
can be generated only by $e_2-e_3$ and $e_2+e_3$ in \eqref{+root}.
When $\sigma$ is non-trivial, write $(x,y,z)=\sigma(v+\rho)-(w+\rho)$.
By using $\rho=(2,1,0)$, $w\in\mathscr W(\Z)$, and (i),
we obtain two cases: (1) $x<0$ or (2) $x=0$ and $y<0$.
We see by \eqref{+root} that $P(x,y,z)=0$ in either case.
Therefore, the multiplicity of $w$ is one by \eqref{Kostant}.
\end{proof}

\subsubsection{}
To construct $W_{a,b,0}$ in Theorem \ref{main1}(v-e),
we need a lemma for $\SO_{6,\C}$ but the assertion is true for semisimple groups.
Denote by $||.||$ the Euclidean norm on $\R^3$.

\begin{lemma}\label{SO6lem}
Let $v$ and $w$ be distinct dominant weights of $\SO_{6,\C}$.
If $v-w$ is a sum of positive roots, then $||v||>||w||$.
\end{lemma}

\begin{proof}
Write $v=w+u$, where $u$ is a (non-empty) sum of positive roots.
Since $v,w\in \mathscr W$, the two inner products $\left\langle v,u\right\rangle$ and $\left\langle w,u\right\rangle$
are non-negative.
Next, we have 
\begin{align*}
\begin{split}
\left\langle v,v\right\rangle - \left\langle w,w\right\rangle&=\left\langle v,v\right\rangle-\left\langle v-u,v-u\right\rangle
=2\left\langle v,u\right\rangle -\left\langle u,u\right\rangle~\text{and}\\
\left\langle v,v\right\rangle - \left\langle w,w\right\rangle&= \left\langle w+u,w+u\right\rangle-\left\langle w,w\right\rangle
=2\left\langle w,u\right\rangle +\left\langle u,u\right\rangle,
\end{split}
\end{align*}
which imply $||v||^2-||w||^2=\left\langle v,u\right\rangle + \left\langle w,u\right\rangle \geq 0$.
If $||v||=||w||$, then $\left\langle v,u\right\rangle=0=\left\langle w,u\right\rangle$.
Hence, $\left\langle u,u\right\rangle=\left\langle v-w,u\right\rangle=0$ but this is absurd.
\end{proof}

Consider the semisimple group  $\SL_{2,\C}\times\SO_{4,\C}$ (of type $A_1^3$)
whose weight lattice is identified with $\Z^3$ in Figure 6 satisfying the conditions:
\begin{enumerate}[(a)]
\item the standard representation $\SL_{2,\C}\times\SO_{4,\C}\to\GL_{6,\C}$ has weights 
$$\{\pm e_1,~\pm e_2,~\pm e_3\};$$
\item the two red arrows are the roots of $\SL_{2,\C}$
and the four blue arrows are the roots of $\SO_{4,\C}$
so that the roots of $\SL_{2,\C}\times\SO_{4,\C}$
coincide with $A_1^L + A_1^S+ A_1^S$ in Definition \ref{color}.
\end{enumerate}

\begin{thm}\label{SO6id}
Under the above identification of the weight lattice of $\SL_{2,\C}\times\SO_{4,\C}$ with $\Z^3$ (the weight lattice of $\SO_{6,\C}$),
any self-dual representation $S$ of $\SO_{6,\C}$ corresponds to a (unique) representation $S'$ of $\SL_{2,\C}\times\SO_{4,\C}$
such that their weights coincide in $\Z^3$.
\end{thm}

\begin{proof}
By the complete reducibility of representations of $\SO_{6,\C}$, the self-duality of $S$, 
and Proposition \ref{SO6fact}(iii),
it suffices to consider two kinds of representations for $(a,b,c)\in \mathscr W(\Z)$ such that $c\geq 0$:
\begin{enumerate}[(I)]
\item $S_{a,b,c}:=U_{a,b,0}$ (self-dual irreducible) if $c=0$;
\item $S_{a,b,c}:=U_{a,b,c}\oplus U_{a,b,c}^\vee=U_{a,b,c}\oplus U_{a,b,-c}$ if $c> 0$. 
\end{enumerate}

We call $S_{a,b,c}$ a \emph{basic self-dual representation} of $\SO_{6,\C}$.
For each $S_{a,b,c}$, the integer $k:=a^2+b^2+c^2\in\Z_{\geq 0}$
is the norm square of any of its highest weights (at most two). 
We call $k$ the \emph{norm} of $S_{a,b,c}$
and we will prove the theorem by induction on $k$.
By Figure 6 and conditions (a),(b) above, 
we can verify four simple cases ($k=0,1,2,3$):\medskip

\noindent \textit{$S_{0,0,0}=U_{0,0,0}$}: we take $S'$ to be the trivial representation $\mathbb{1}$.\medskip

\noindent \textit{$S_{1,0,0}=U_{1,0,0}$}: we take $S'$ to be the standard representation 
$\SL_{2}\times\SO_{4}\to\GL_{6}$.\medskip

\noindent \textit{$S_{1,1,0}=U_{1,1,0}$}: this is the $15$-dimensional adjoint representation whose
 weights are the green and blue arrows (multiplicity $1$) together with the origin (multiplicity $3$). 
We take 
$$S'=(\SL_2\times \SO_4, \St\otimes\St)\oplus (\SL_2\times \SO_4, \mathbb{1}\otimes\mathrm{Adj})\oplus \mathbb{1}.$$

\noindent \textit{$S_{1,1,1}=U_{1,1,1}\oplus U_{1,1,-1}$}: this is given by the $20$-dimensional
$(\SL_4, S^2(\St)\oplus S^2(\St)^\vee)$ whose 
weights are the eight corners of the unit cube (multiplicity $1$) and $\{\pm e_1,\pm e_2,\pm e_3\}$ (multiplicity $2$).
We take 
$$S'=(\SL_2\times \SO_4, \St\otimes\mathrm{Adj})\oplus (\SL_2\times \SO_4, \mathbb{1}\otimes\St^{\oplus 2}).$$

\begin{prop}\label{induction}
Decompose the self-dual tensor product representation $S_{a,b,c}\otimes S_{a',b',c'}$ as
\begin{equation}\label{Sdecompose}
\bigoplus_{j} S_{a_j,b_j,c_j}.
\end{equation}
The representation $S_{a+a',b+b',c+c'}$ satisfies the following assertions.
\begin{enumerate}[(i)]
\item It is a multiplicity one summand in the decomposition.
\item It has the largest norm among all the summands and it is the unique one with such norm.
\end{enumerate}
\end{prop}

\begin{proof}
This result follows from three things:
\begin{itemize}
\item Lemma \ref{SO6lem};
\item the fact that if $U_1$ and $U_2$ are two irreducible representations
with highest weights $v_1$ and $v_2$ respectively, then $v_1+v_2$ is a multiplicity one highest weight of $U_1\otimes U_2$
and any weight $w$ of $U_1\otimes U_2$ is $v_1+v_2$ minus some positive roots;
\item if $c$ and $c'$ are positive, then $c+c'>|c-c'|$.
\end{itemize}
\end{proof}

Next, consider $S_{a,b,c}$ with norm $k\geq 4$ and suppose the theorem is true for
all basic self-dual representations with norms strictly less than $k$. 
Since $S_{a,b,c}$ is a multiplicity one summand in the decomposition \eqref{Sdecompose} of
the tensor product
\begin{enumerate}[(1)]
\item $S_{a-1,b,c}\otimes S_{1,0,0}$ \hspace{.1in} if $a>b$;
\item $S_{a-1,b-1,c}\otimes S_{1,1,0}$ \hspace{.1in}if $a=b>c$;
\item $S_{a-1,b-1,c-1}\otimes S_{1,1,1}$ \hspace{.1in}if $a=b=c$
\end{enumerate}
by Proposition \ref{induction}(i)
and the induction hypothesis imply that
these three tensor products satisfy the assertion, we are done by Proposition \ref{induction}(ii)
and applying again the induction hypothesis
on the non-$S_{a,b,c}$ summands in the decomposition.
\end{proof}

The following consequence is immediate.

\begin{cor}\label{SO6cor}
For each $(a,b,0)\in\mathscr W(\Z)$, the unique representation $(A_1^L\times A_1^S\times A_1^S, W_{a,b,0})$
in Theorem \ref{main1}(v-e) is given by  $(\SL_{2,\C}\times \SO_{4,\C}, U_{a,b,0}')$
in Theorem \ref{SO6id}.
\end{cor}

\subsection{Proofs of Theorem \ref{main1}(v)}
Since $\bG$ is of type $A_3$ and $V=(\bG,\C^n)$ is self-dual irreducible,
$V$ is given by the image of $(\SO_{6,\C},U_{a,b,0})$ for some $(a,b,0)\in\mathscr W(\Z)$ by Proposition \ref{SO6fact}.
Since $W=(\bH,\C^n)$ and $V$ have the same formal character but they are not weakly equivalent, 
the root system $\Phi_\bH$ is one of 
the four subsystems of $C_3$ in \eqref{4case},
specified in Definition \ref{color}.
We need to know which $(a,b,0)\in\mathscr W(\Z)$ is possible for which subsystem.

\subsubsection{Case $\Phi_\bH=\{C_3,~ A_1^L\times B_2,~ A_1^L \times A_1^L \times A_1^L\}$}
Identify $\{\pm e_1,~\pm e_2,~\pm e_3\}$ in Figure 6 as the weights of the standard representation of $\Sp_{6,\C}$ 
so that the $C_3$-root system gives the roots (resp. $\Z^3$ gives the weight lattice) of $\Sp_{6,\C}$. 
Since there are natural inclusions
\begin{equation}\label{chain}
\SL_{2,\C}\times\SL_{2,\C}\times\SL_{2,\C}\subset \SL_{2,\C}\times\Sp_{4,\C}\subset \Sp_{6,\C},
\end{equation}
we can assume the roots of $\SL_{2,\C}\times\Sp_{4,\C}$ and $\SL_{2,\C}\times\SL_{2,\C}\times\SL_{2,\C}$
are given by respectively $A_1^L+B_2$ and $A_1^L + A_1^L+ A_1^L$ in Definition \ref{color}.

Since the two standard representations $(\Sp_{6,\C},\St)$ and $U_{1,0,0}=(\SO_{6,\C},\St)$ have the same formal character,
the images (as $-I$ belongs to the kernel) of $(\Sp_{6,\C},\Lambda^2(\St))$\footnote{This is
the sum of a $14$-dimensional irreducible representation and the trivial representation.} 
and $U_{1,1,0}=(\SO_{6,\C},\Lambda^2(\St))$
also have the same formal character. By \cite[Theorem 4(b)]{LP90},
there is a $64$-dimensional irreducible representation of $\Sp_{6,\C}$
that has the same formal character as $U_{2,1,0}$. 
Both representations are faithful since $(2,1,0)$ does not belong to the root lattice.
These three representations give Theorem \ref{main1}(v-a,b,c) for $C_3$.
By restricting them using \eqref{chain}, we obtain Theorem \ref{main1}(v-d)
for $A_1^L\times B_2$ and $A_1^L \times A_1^L\times A_1^L$.
For instance, the restriction of $(\Sp_{6,\C},\Lambda^2(\St))$ to $\SL_{2,\C}\times\SL_{2,\C}\times\SL_{2,\C}$ gives
\begin{equation}\label{3A1a}
(A_1^L \times A_1^L\times A_1^L, (\St\otimes\St\otimes\mathbb{1}) \oplus (\St\otimes\mathbb{1}\otimes\St) 
\oplus  (\mathbb{1}\otimes \St\otimes\St) \oplus \mathbb{1}^{\oplus 3}).
\end{equation}

\smallskip

\subsubsection{}
We need to show that the representations considered above
are the only representations of $C_3$, $A_1^L\times B_2$, $A_1^L \times A_1^L \times A_1^L$ that are
possible. Given the inclusions \eqref{chain}, this is true by the following result.

\begin{prop}\label{long}
If the weights of $W=(\bH,\C^n)$ are given by $\Xi_{a,b,0}$ (Definition \ref{SO6def})
and the root system $\Phi_{\bH}=A_1^L + A_1^L + A_1^L$, then $(a,b)$ belongs to $\{(1,0),(1,1),(2,1)\}$.
\end{prop}

\begin{proof}
The root system $A_1^L + A_1^L + A_1^L$ consists of the red and orange arrows in Figure 6.
For $1\leq i\leq 3$, the standard representation of the $i$th $A_1^L$-factor has $\pm e_i$ as weights.

For any $a'\in\Z$, we define 
$$\Xi_{a,b,0}^{(a')}:=\Xi_{a,b,0}\cap \{x=a'\}.$$
By considering $\Xi_{a,b,0}^{(a)}$ (which is \eqref{Square})
and Proposition \ref{Uab0fact}(iv)--(vi), we obtain a length $b+1$ hypercubic representation 
$\psi_b$ of $A_1^L \times A_1^L$ (see Definition \ref{rectdef})
such that 
$$(A_1^L,S^a(\St))\otimes (A_1^L \times A_1^L,\psi_b)$$ 
is a summand of $W$. Since $(\pm b,0)$ and $(0,\pm b)$ are the four weights of $\psi_b$ at the corners,
it follows from Table 2 in $\mathsection\ref{3.1}$ that $b$ can only be $0$ or $1$.
We first consider three cases $(a,b)\in\{(2,0),~(3,1),~(4,1)\}$.\\

\noindent \textit{Case $(a,b)=(2,0)$}.
The representation $U_{2,0,0}  = (\SO_{6,\C},S^2(\St)-\mathbb{1})$ is $20$-dimensional.
The weights $\Xi_{2,0,0}^{(0)}$ and $\Xi_{2,0,0}^{(2)}$ are illustrated in a figure.
Since $(2,0,0)$ is highest, $W$ must contain $U:=(A_1^L,S^2(\St))\otimes (A_1^L \times A_1^L,\mathbb{1})$ as a summand, 
which takes away the zero weight once.
Thus, we obtain $W-U=(A_1^L,\mathbb{1})\otimes (A_1^L \times A_1^L,\psi_2)$ and
$\psi_2$ is hypercubic of length 3 such that $(\pm 2,0)$ and $(0,\pm 2)$
are the four weights at the corners. This is impossible.\\

\begin{figure}[htbp]
    \centering
    \begin{tikzpicture}[
        dot/.style={circle, fill=black, inner sep=0pt, minimum size=6pt}
    ]

        \begin{scope}[yshift=0cm]
            \node[dot] at (0,1.6) {};    
            \node[dot] at (0,-1.6) {};   
            \node[dot] at (-1.6,0) {};   
            \node[dot] at (1.6,0) {};    
            
            \node[dot] at (-0.8,0.8) {};   
            \node[dot] at (0.8,0.8) {};    
            \node[dot] at (-0.8,-0.8) {};  
            \node[dot] at (0.8,-0.8) {};   
            
            \node[dot] at (0,0) {};
            \node[anchor=west, font=\scriptsize] at (0.1,0) {2};
            
            \node at (0,-2.2) {$\Xi_{2,0,0}^{(0)}$};
        \end{scope}

        \begin{scope}[xshift=7.5cm, yshift=0cm]
            \node[dot] at (0,0) {};
            \node at (0,-2.2) {$\Xi_{2,0,0}^{(2)}$};
        \end{scope}

        \begin{scope}[yshift=-5.8cm]
            \foreach \i in {-2,-1,0,1,2} {
                \foreach \j in {-2,-1,0,1,2} {
                    \pgfmathtruncatemacro{\testi}{abs(\i)}
                    \pgfmathtruncatemacro{\testj}{abs(\j)}
                    
                    \pgfmathtruncatemacro{\iscorner}{0}
                    \ifnum\testi=2 \ifnum\testj=2 \pgfmathtruncatemacro{\iscorner}{1} \fi \fi
                    
                    \ifnum\iscorner=1
                    \else
                        \pgfmathsetmacro{\posX}{0.8*(\i+\j)}
                        \pgfmathsetmacro{\posY}{0.8*(\i-\j)}
                        \node[dot] at (\posX, \posY) {};
                        
                        \pgfmathsetmacro{\labelX}{\posX + 0.1}
                        
                        \ifnum\i=0 \ifnum\j=0 \node[anchor=west, font=\scriptsize] at (\labelX, \posY) {7}; \fi \fi
                        \ifnum\i=1 \ifnum\j=0 \node[anchor=west, font=\scriptsize] at (\labelX, \posY) {5}; \fi \fi
                        \ifnum\i=0 \ifnum\j=1 \node[anchor=west, font=\scriptsize] at (\labelX, \posY) {5}; \fi \fi
                        \ifnum\i=-1 \ifnum\j=0 \node[anchor=west, font=\scriptsize] at (\labelX, \posY) {5}; \fi \fi
                        \ifnum\i=0 \ifnum\j=-1 \node[anchor=west, font=\scriptsize] at (\labelX, \posY) {5}; \fi \fi
                        \ifnum\i=1 \ifnum\j=1 \node[anchor=west, font=\scriptsize] at (\labelX, \posY) {4}; \fi \fi
                        \ifnum\i=-1 \ifnum\j=-1 \node[anchor=west, font=\scriptsize] at (\labelX, \posY) {4}; \fi \fi
                        \ifnum\i=1 \ifnum\j=-1 \node[anchor=west, font=\scriptsize] at (\labelX, \posY) {4}; \fi \fi
                        \ifnum\i=-1 \ifnum\j=1 \node[anchor=west, font=\scriptsize] at (\labelX, \posY) {4}; \fi \fi
                    \fi
                }
            }
            \node at (0,-3.2) {$\Xi_{3,1,0}^{(0)}$};
        \end{scope}

        \begin{scope}[xshift=7.5cm, yshift=-5.8cm]
            \foreach \i in {-1,0,1} {
                \foreach \j in {-1,0,1} {
                    \pgfmathsetmacro{\posX}{0.8*(\i+\j)}
                    \pgfmathsetmacro{\posY}{0.8*(\i-\j)}
                    \node[dot] at (\posX, \posY) {};
                    \pgfmathsetmacro{\labelX}{\posX + 0.1}
                    
                    \ifnum\i=0 \ifnum\j=0 \node[anchor=west, font=\scriptsize] at (\labelX, \posY) {4}; \fi \fi
                    \ifnum\i=1 \ifnum\j=0 \node[anchor=west, font=\scriptsize] at (\labelX, \posY) {2}; \fi \fi
                    \ifnum\i=0 \ifnum\j=1 \node[anchor=west, font=\scriptsize] at (\labelX, \posY) {2}; \fi \fi
                    \ifnum\i=-1 \ifnum\j=0 \node[anchor=west, font=\scriptsize] at (\labelX, \posY) {2}; \fi \fi
                    \ifnum\i=0 \ifnum\j=-1 \node[anchor=west, font=\scriptsize] at (\labelX, \posY) {2}; \fi \fi
                }
            }
            \node at (0,-3.2) {$\Xi_{3,1,0}^{(2)}$};
        \end{scope}

        \begin{scope}[yshift=-13.5cm]
            \foreach \i in {-2,-1,0,1,2} {
                \foreach \j in {-2,-1,0,1,2} {
                    \pgfmathsetmacro{\posX}{0.8*(\i+\j)}
                    \pgfmathsetmacro{\posY}{0.8*(\i-\j)}
                    \node[dot] at (\posX, \posY) {};
                    \pgfmathsetmacro{\labelX}{\posX + 0.1}
                    
                    \pgfmathtruncatemacro{\testi}{abs(\i)}
                    \pgfmathtruncatemacro{\testj}{abs(\j)}
                    
                    \pgfmathtruncatemacro{\isdone}{0}
                    
                    \ifnum\i=0 \ifnum\j=0 \node[anchor=west, font=\scriptsize] at (\labelX, \posY) {8}; \pgfmathtruncatemacro{\isdone}{1} \fi \fi
                    
                    \ifnum\i=1 \ifnum\j=0 \node[anchor=west, font=\scriptsize] at (\labelX, \posY) {6}; \pgfmathtruncatemacro{\isdone}{1} \fi \fi
                    \ifnum\i=0 \ifnum\j=1 \node[anchor=west, font=\scriptsize] at (\labelX, \posY) {6}; \pgfmathtruncatemacro{\isdone}{1} \fi \fi
                    \ifnum\i=-1 \ifnum\j=0 \node[anchor=west, font=\scriptsize] at (\labelX, \posY) {6}; \pgfmathtruncatemacro{\isdone}{1} \fi \fi
                    \ifnum\i=0 \ifnum\j=-1 \node[anchor=west, font=\scriptsize] at (\labelX, \posY) {6}; \pgfmathtruncatemacro{\isdone}{1} \fi \fi
                    
                    \ifnum\i=1 \ifnum\j=1 \node[anchor=west, font=\scriptsize] at (\labelX, \posY) {5}; \pgfmathtruncatemacro{\isdone}{1} \fi \fi
                    \ifnum\i=-1 \ifnum\j=-1 \node[anchor=west, font=\scriptsize] at (\labelX, \posY) {5}; \pgfmathtruncatemacro{\isdone}{1} \fi \fi
                    \ifnum\i=1 \ifnum\j=-1 \node[anchor=west, font=\scriptsize] at (\labelX, \posY) {5}; \pgfmathtruncatemacro{\isdone}{1} \fi \fi
                    \ifnum\i=-1 \ifnum\j=1 \node[anchor=west, font=\scriptsize] at (\labelX, \posY) {5}; \pgfmathtruncatemacro{\isdone}{1} \fi \fi
                    
                    \ifnum\testi=2 \ifnum\testj=2 \pgfmathtruncatemacro{\isdone}{1} \fi \fi
                    
                    \ifnum\isdone=0
                        \node[anchor=west, font=\scriptsize] at (\labelX, \posY) {2};
                    \fi
                }
            }
            \node at (0,-3.9) {$\Xi_{4,1,0}^{(1)}$};
        \end{scope}

        \begin{scope}[xshift=7.5cm, yshift=-13.5cm]
            \foreach \i in {-1,0,1} {
                \foreach \j in {-1,0,1} {
                    \pgfmathsetmacro{\posX}{0.8*(\i+\j)}
                    \pgfmathsetmacro{\posY}{0.8*(\i-\j)}
                    \node[dot] at (\posX, \posY) {};
                    \pgfmathsetmacro{\labelX}{\posX + 0.1}
                    
                    \ifnum\i=0 \ifnum\j=0 \node[anchor=west, font=\scriptsize] at (\labelX, \posY) {4}; \fi \fi
                    \ifnum\i=1 \ifnum\j=0 \node[anchor=west, font=\scriptsize] at (\labelX, \posY) {2}; \fi \fi
                    \ifnum\i=0 \ifnum\j=1 \node[anchor=west, font=\scriptsize] at (\labelX, \posY) {2}; \fi \fi
                    \ifnum\i=-1 \ifnum\j=0 \node[anchor=west, font=\scriptsize] at (\labelX, \posY) {2}; \fi \fi
                    \ifnum\i=0 \ifnum\j=-1 \node[anchor=west, font=\scriptsize] at (\labelX, \posY) {2}; \fi \fi
                }
            }
            \node at (0,-3.9) {$\Xi_{4,1,0}^{(3)}$};
        \end{scope}

    \end{tikzpicture}
\end{figure}

\noindent \textit{Cases $(a,b)=(4,1)$ and $(3,1)$}.
The weights  $\Xi_{4,1,0}^{(1)}$ and $\Xi_{4,1,0}^{(3)}$ (resp. $\Xi_{3,1,0}^{(0)}$ and $\Xi_{3,1,0}^{(2)}$) are illustrated in a figure.
Note that $\dim U_{4,1,0}=384$ (resp. $\dim U_{3,1,0}=175$) can be computed by Proposition \ref{Uab0fact}(ii).
We handle only the case $(a,b)=(4,1)$ since the other one follows by similar arguments.
By Proposition \ref{Uab0fact}(iv), $\Xi_{4,1,0}^{(3)}+(2,0,0)$ has empty intersection with $\Xi_{4,1,0}$.
Thus, there is a representation $(A_1^L\times A_1^L, \psi)$ such that 
$$U:=(A_1^L, S^3(\St))\otimes (A_1^L\times A_1^L, \psi)$$
is a summand of $W$ and the multiset $\Xi_{4,1,0}^{(3)}$ belongs to the weight of $U$.
Then $W-U$ has a summand
$$U':=(A_1^L, \St)\otimes (A_1^L\times A_1^L, \psi')$$
such that the weights of $\psi'$ are given by 
``$\Xi_{4,1,0}^{(1)}$ minus $\Xi_{4,1,0}^{(3)}$'':\\

  \begin{figure}[htbp]
    \centering
    \begin{tikzpicture}[
        dot/.style={circle, fill=black, inner sep=0pt, minimum size=6pt}
    ]
					\begin{scope}[yshift=-13.5cm]
            \foreach \i in {-2,-1,0,1,2} {
                \foreach \j in {-2,-1,0,1,2} {
                    \pgfmathsetmacro{\posX}{0.8*(\i+\j)}
                    \pgfmathsetmacro{\posY}{0.8*(\i-\j)}
                    \node[dot] at (\posX, \posY) {};
                    \pgfmathsetmacro{\labelX}{\posX + 0.1}
                    
                    \pgfmathtruncatemacro{\testi}{abs(\i)}
                    \pgfmathtruncatemacro{\testj}{abs(\j)}
                    
                    \pgfmathtruncatemacro{\isdone}{0}
                    
                    \ifnum\i=0 \ifnum\j=0 \node[anchor=west, font=\scriptsize] at (\labelX, \posY) {4}; \pgfmathtruncatemacro{\isdone}{1} \fi \fi
                    
                    \ifnum\i=1 \ifnum\j=0 \node[anchor=west, font=\scriptsize] at (\labelX, \posY) {4}; \pgfmathtruncatemacro{\isdone}{1} \fi \fi
                    \ifnum\i=0 \ifnum\j=1 \node[anchor=west, font=\scriptsize] at (\labelX, \posY) {4}; \pgfmathtruncatemacro{\isdone}{1} \fi \fi
                    \ifnum\i=-1 \ifnum\j=0 \node[anchor=west, font=\scriptsize] at (\labelX, \posY) {4}; \pgfmathtruncatemacro{\isdone}{1} \fi \fi
                    \ifnum\i=0 \ifnum\j=-1 \node[anchor=west, font=\scriptsize] at (\labelX, \posY) {4}; \pgfmathtruncatemacro{\isdone}{1} \fi \fi
                    
                    \ifnum\i=1 \ifnum\j=1 \node[anchor=west, font=\scriptsize] at (\labelX, \posY) {4}; \pgfmathtruncatemacro{\isdone}{1} \fi \fi
                    \ifnum\i=-1 \ifnum\j=-1 \node[anchor=west, font=\scriptsize] at (\labelX, \posY) {4}; \pgfmathtruncatemacro{\isdone}{1} \fi \fi
                    \ifnum\i=1 \ifnum\j=-1 \node[anchor=west, font=\scriptsize] at (\labelX, \posY) {4}; \pgfmathtruncatemacro{\isdone}{1} \fi \fi
                    \ifnum\i=-1 \ifnum\j=1 \node[anchor=west, font=\scriptsize] at (\labelX, \posY) {4}; \pgfmathtruncatemacro{\isdone}{1} \fi \fi
                    
                    \ifnum\testi=2 \ifnum\testj=2 \pgfmathtruncatemacro{\isdone}{1} \fi \fi
                    
                    \ifnum\isdone=0
                        \node[anchor=west, font=\scriptsize] at (\labelX, \posY) {2};
                    \fi
                }
            }

        \end{scope}
				    \end{tikzpicture}
\end{figure}

\noindent By considering the multiplicity of the zero weight, one sees that this is impossible.\\

Lemma \ref{move}  below and the above arguments for $(a,b)=(2,0)$ and $(4,1)$ imply that 
the remaining cases are also impossible.
\end{proof}

\begin{lemma}\label{move}
If $b\leq a'\leq a$, then the two multisets  $\Xi_{a,b,0}^{(a')}+(1,0,0)$
and $\Xi_{a+1,b,0}^{(a'+1)}$   are equal.
\end{lemma}

\begin{proof}
By Kostant's multiplicity formula \cite[Proposition 25.21]{FH91}, the multiplicity of $(a',y,z)$ in $\Xi_{a,b,0}$ is
\begin{equation}\label{KMF1}
\sum_{\sigma\in W_{A_3}}(-1)^{\mathrm{sgn}(\sigma)}P(\sigma(a+2,b+1,0)-(a'+2,y+1,z))
\end{equation}
and the multiplicity of $(a'+1,y,z)$ in $\Xi_{a+1,b,0}$ is
\begin{equation}\label{KMF2}
\sum_{\sigma\in W_{A_3}}(-1)^{\mathrm{sgn}(\sigma)}P(\sigma(a+3,b+1,0)-(a'+3,y+1,z)),
\end{equation}
where $P(\mu)$ counts the number of ways to write $\mu\in\Z^3$ as a sum of positive roots \eqref{+root}.

Consider the inner terms of \eqref{KMF1} and \eqref{KMF2}.
If $\sigma\in W_{A_3}$ is one of the four elements such that 
$$\sigma(2,1,0)\in\{(2,1,0),~(2,-1,0),~(2,0,1),~(2,0,-1)\},$$
the two inner terms are equal.
Otherwise, the $x$-coordinate of $\sigma(a+2,b+1,0)-(a'+2,y+1,z)$ (resp. $\sigma(a+3,b+1,0)-(a'+3,y+1,z)$)
is less than or equal to $(b+1)-(a'+2)=b-a'-1$, which is negative by $b\leq a'$.
This implies that both inner terms are zero. Hence, the two multisets are equal.
\end{proof}

\subsubsection{}
Finally, the representations $W_{a,b,0}$ of $A_1^L\times  A_1^S\times A_1^S$ in Theorem \ref{main1}(v) are constructed in Corollary \ref{SO6cor}.
One can check that they are distinct from the $A_1^L\times A_1^L\times A_1^L$-representations in Theorem \ref{main1}(iv).
For instance, the two $64$-dimensional representations are not equivalent
because one is a representation of $\SL_{2,\C}\times\SO_{4,\C}$ and the other is 
a faithful representation of $\SL_{2,\C}\times\SL_{2,\C}\times\SL_{2,\C}$.
This completes the proof of Theorem \ref{main1}.

\section{$\lambda$-independence of type $A$ algebraic monodrmoy groups}
\subsection{Some results for strictly compatible systems}
Let $K$ and $E$ be number fields, and 
$$\rho_{\lambda} : \mathrm{Gal}_{K} \to \mathrm{GL}_n(\overline{E}_{\lambda})$$ 
be a semisimple $\lambda$-adic representation with algebraic monodromy group $\bG_\lambda$. We call $\rho_\lambda$ 
\begin{itemize}
\item \emph{Lie-irreducible} if the representation $\bG_\lambda^\circ\hto\GL_{n,\overline E_\lambda}$ is irreducible;
\item \emph{of type $A$} (resp. type $A_1$) if each simple factor of the Lie algebra $\mathrm{Lie}(\bG_\lambda)$ is of type $A$ (resp. type $A_1$);
\item \emph{residually irreducible} if its residual representation $\bar\rho_\lambda:\Gal_K\to \GL_n(\overline\F_\lambda)$ is irreducible,
where $\overline\F_\lambda\simeq \overline\F_\ell$ is the residue field of $\overline{E}_{\lambda}$;
\item \emph{regular} if it is unramified almost everywhere, $\rho_\lambda$ is de Rham at any $v$ above $\ell$,
and the Hodge-Tate numbers 
$\mathrm{HT}_\tau(\rho_\lambda)$ consists of $n$ distinct numbers for any embedding $\tau: K \hto \overline E_\lambda$.
\end{itemize}

\begin{defi}\label{wcsdef}\cite[$\mathsection5$]{BLGGT14},\cite[$\mathsection1$]{PT15}
    A semisimple $E$-compatible system 
		$$\{\rho_{\lambda} : \mathrm{Gal}_{K} \to \mathrm{GL}_n(\overline{E}_{\lambda})\}_{\lambda\in\Sigma_E}$$ 
		is called a \emph{strictly compatible system} if the following conditions are satisfied.
    \begin{enumerate}
        \item[(a)] For each $\lambda\in\Sigma_E$ and $v\in S_\ell$, 
the local representation $\rho_{\lambda}|_{\Gal_{K_v}}$ is de Rham and is further crystalline if $v \not\in S$.
        \item[(b)] For each embedding $\tau: K\hookrightarrow \overline E$, there is a multiset of $n$ integers $\mathrm{HT}_\tau$
				such that the Hodge-Tate numbers $\mathrm{HT}_{i\circ\tau}(\rho_{\lambda})=\mathrm{HT}_{\tau}$ 
				for any $\lambda$ and any $i:\overline E\hookrightarrow \overline E_\lambda$ over $E$.
        \item[(c)] For $\lambda\in\Sigma_E$ and $v\notin S_\ell$, 
				the semisimplified Weil-Deligne representation $\iota \mathrm{WD}(\rho_{\lambda}|_{\mathrm{Gal}_{K_v}})^{F-ss}$ is independent of $\lambda$
				and $\iota:\overline{E}_\lambda\stackrel{\simeq}{\rightarrow} \C$.
    \end{enumerate}
The strictly compatible system $\{\rho_{\lambda}\}$ is said to be \emph{regular} if some (and hence all) $\rho_{\lambda}$ is regular. 
\end{defi}

\begin{remark}
If $K$ is totally real or CM field, one attaches to a regular algebraic, polarized, cuspidal automorphic representation $\pi$ 
of $\mathrm{GL}_n(\mathbb A_K)$  a regular strictly compatible system 
$$\{\rho_{\pi,\lambda}: \mathrm{Gal}_K \to \mathrm{GL}_n(\overline E_{\lambda})\}_{\lambda\in\Sigma_E}$$ 
for some $E$ (cf. \cite[$\mathsection~2.1$]{BLGGT14} and the references therein). The Galois representation $\rho_{\pi,\lambda}$
(resp. compatible system  $\{\rho_{\pi,\lambda}\}$) is said to be \emph{automorphic}.
\end{remark}

We have the following big image result for type $A$-subrepresentations of $\GL_n(E_\lambda)$-valued strictly compatible systems.

\begin{thm}\cite[Theorem 1.2, Theorem 3.12(v)]{Hui23a},\cite[Proposition 2.11]{Hui23b}\label{big}
Let  
$$\{\rho_\lambda:\Gal_K\to\GL_n(E_\lambda)\}_{\lambda\in\Sigma_E}$$
be a strictly compatible system of a number field $K$. 
For almost all $\lambda\in\Sigma_E$, the following assertions hold.
\begin{enumerate}[(i)]
\item  If $\sigma_\lambda$ is a type $A$ irreducible subrepresentation
of $\rho_\lambda\otimes\overline E_\lambda$, then the residual representation $\bar\sigma_\lambda$ is also irreducible.
\item If $\sigma_\lambda$ is a type $A$ Lie-irreducible subrepresentation
of $\rho_\lambda\otimes\overline E_\lambda$, then the restriction $\bar\sigma_\lambda|_{\Gal_{K^{ab}}}$ is also irreducible,
where $K^{ab}$ is the maximal abelian extension of $K$.
\end{enumerate}
\end{thm}

By combining a potential automorphy theorem \cite[Theorem C]{BLGGT14}, Theorem \ref{big}(ii), and 
an oddness criterion \cite[Lemma 2.1]{CG13}, we have 
the following potential automorphy result on certain regular three-dimensional subrepresentations
in a $\GL_n(E_\lambda)$-valued strictly compatible system of totally real field.

\begin{prop}{\cite[Proposition 2.12(b)]{Hui23b}}\label{prop_SO3 potential automorphy}
    Let $K$ be a totally real field and 
		$$\{\rho_{\lambda}:\mathrm{Gal}_{K} \to \mathrm{GL}_n(E_{\lambda})\}_{\lambda\in\Sigma_E}$$ 
		be a strictly compatible system. 
		For almost all $\lambda\in\Sigma_E$, if $\sigma_{\lambda}$ is a regular three-dimensional subrepresentation of $\rho_{\lambda} \otimes \overline{E}_{\lambda}$ such that the derived subgroup $\bG_{\sigma_{\lambda}}^{\mathrm{der}}$ of its algebraic monodromy group is $\mathrm{SO}_3$ (as a group embedded in $\mathrm{GL_3}$), then there is a finite Galois totally real extension $K'/K$ such that $\sigma_{\lambda}|_{\mathrm{Gal}_{K'}}$ is attached to a regular algebraic polarized cuspidal automorphic representation of $\mathrm{GL}_3(\mathbb A_{K'})$. Moreover, such a subrepresentation $\sigma_{\lambda}$ is a part of a strictly compatible system of $K$.
\end{prop}
\smallskip

\subsection{Proof of Theorem \ref{main3}}
\subsubsection{}\label{6.2.1}
It suffices to establish Theorem \ref{main3}(i) because 
\begin{itemize}
\item Theorem \ref{main3}(i) implies Theorem \ref{main3}(ii);
\item Theorem \ref{main3}(ii), $\rho_\lambda$ being type $A$ for all $\lambda$, and Theorem \ref{big}(i) imply Theorem \ref{main3}(iii).
\end{itemize}
\smallskip

Since $\{\rho_\lambda\}$ is connected and $\bG_{\lambda_0}^{\der}$ is irreducible on the ambient space,
it follows that $\bG_{\lambda_0}=\bG_{\lambda_0}^{\der}$ or $\G_m\bG_{\lambda_0}^{\der}$,
where $\G_m\subset\GL_n$ is the homothety.
By twisting $\{\rho_\lambda\}$ with the compatible system of $\ell$-adic cyclotomic characters,
we may assume $\bG_{\lambda_0}=\G_m\bG_{\lambda_0}^{\der}$. Hence, Theorem \ref{Serre-Hui}(iii) implies that
\begin{enumerate}[(1)]
\item $\bG_{\lambda}=\G_m\bG_{\lambda}^{\der}$ for all $\lambda$ and 
\item the formal character of $\bG_{\lambda,\C}^{\der}\subset\GL_{n,\C}$ is independent of $\lambda$.
\end{enumerate}

\noindent By (1), it suffices to show that the conjugacy class of $\bG_{\lambda,\C}^{\der}$ in $\GL_{n,\C}$ is independent of $\lambda$.\\

Write $\bG:=\bG_{\lambda_0,\C}^{\der}$ and $\bH:=\bG_{\lambda,\C}^{\der}$. Without loss of generality,
let $\bT$ be a common maximal torus of $\bG$ and $\bH$ in $\GL_{n,\C}$ by (2).
Then the root systems $\Phi_\bG$ and $\Phi_\bH$ are subsystems of $\Psi_\bT$ (Definition \ref{rs'}).
Since $\bG$ is of type $A$ and irreducible, we obtain the tensor decomposition
\begin{equation}\label{factorG}
(\bG,\C^n)=\bigotimes_{1\leq i\leq s}(\bG_i,V_i)
\end{equation}
such that $\mathrm{Lie}(\bG_1)=A_1^t$ (some $t\geq 0$) and
$\mathrm{Lie}(\bG_i)=A_{m_i}$ (some $m_i>1$) for all $i>1$.
This and Theorem \ref{main1} give a coproduct
$\Psi_\bT=\coprod_{1\leq i\leq s} \Psi_i$ and 
the tensor decomposition
\begin{equation}\label{factorH}
(\bH,\C^n)=\bigotimes_{1\leq i\leq s}(\bH_i,W_i)
\end{equation}
such that 
$$\Phi_{\bG_i}=\Psi_i^\circ\subset \Psi_i\supset \Phi_{\bH_i}$$
for all $i$ and Theorem \ref{main1}(i)--(v) hold.
If we can show that $\Phi_{\bG_i}=\Phi_{\bH_i}$ for all $i$, then $\Phi_{\bG}=\Phi_{\bH}$
and thus $\bG$ and $\bH$ are conjugate (i.e., the conjugacy class of $\bG_{\lambda,\C}^{\der}$ in $\GL_{n,\C}$ is independent of $\lambda$) by Proposition \ref{invroots}.

\begin{prop}\label{prop1}
For all $i>1$, the root systems $\Phi_{\bG_i}$ and $\Phi_{\bH_i}$ coincide. 
In particular, the conjugacy class of $\bG_{\lambda,\C}^{\der}\subset\GL_{n,\C}$
is independent of $\lambda$ if $t=0$.
\end{prop}

\begin{proof}
If the first assertion is false for some $i>1$, then $(\bG_i,V_i)$ and $(\bH_i,W_i)$ are not weakly equivalent.
Theorem \ref{main1}(ii) asserts that $V_i$ is a self-dual irreducible representation of $A_2$ or $A_3$.
As $n$ is not divisible by $6$ (the condition \ref{main3}(b)), $(\bG_i,V_i)$ cannot be $(\SO_{6,\C},\St)$.
Then the self-dual irreducible $V_i$ is not a multiplicity-free by the classification result \cite[Theorem 4.6.3]{How92}.
Hence, $(\bG_{\lambda_0,\C}=\G_m\bG_{\lambda_0}^{\der},\C^n)$ is also not multiplicity-free, which
contradicts the regularity of $\rho_{\lambda_0}$ (the condition \ref{main3}(c)) by \cite[Lemmas 2.2.4 and 2.2.6]{Pat19}.
\end{proof}

\begin{cor}\label{corprop1}
The Lie algebra $\mathrm{Lie}(\bH_1)$ is also $A_1^t$ and thus $\mathrm{Lie}(\bG_{\lambda,\C}^{\der})$
is independent of $\lambda$.
\end{cor}

\begin{proof}
Without loss of generality, suppose $t\geq 1$. Since $\dim W_1$ divides $n$ and 
$n$ is not divisible by $4$ or $9$ (the condition \ref{main3}(b)),
the set of lengths of the rectangular representation $(\bH_1,W_1)$ has at most one $2$ and at most one $3$.
Hence, $\mathrm{Lie}(\bH_1)=A_1^t$ by Corollary \ref{classcor}(i).
The second assertion follows from the first and Proposition \ref{prop1}.
\end{proof}

It remains to show that $\Phi_{\bG_1}=\Phi_{\bH_1}$ if $t\geq 1$ (Corollary \ref{finish}).
This will be done in next subsection.

\subsubsection{}
Corollary \ref{corprop1} asserts that the number of $A_1$-factors of $\bG_\lambda$ 
is independent of $\lambda$, which is equal to $t$.
Suppose $t\geq 1$ in this subsection. Since $\Gal_K$ acts on $\mathrm{Lie}(\bG_\lambda^{\der})$ through the
adjoint representation of $\bG_\lambda$, we obtain $3$-dimensional representations
\begin{equation}\label{trepn}
\psi_\lambda^{(j)}:\Gal_K\to \SO_3(\overline E_\lambda)\subset\GL_3(\overline E_\lambda)~\text{for all}~1\leq j\leq t,
\end{equation}
attached to the $A_1$-factors of $\mathrm{Lie}(\bG_\lambda^{\der})$ such that each image is Zariski dense in $\SO_3$.
Since $\{\rho_\lambda\otimes\rho_\lambda^\vee\}$ is also a strictly compatible system and 
$\mathrm{Lie}(\bG_\lambda^{\der})$ is a subrepresentation of $\rho_\lambda\otimes\rho_\lambda^\vee$,
each $\psi_\lambda^{(j)}$ is de Rham at any $v\in\Sigma_K$ above $\ell$.

\begin{prop}\label{dHT}
The three dimensional representation $\psi_\lambda^{(j)}$ is regular for all $1\leq j\leq t$. 
\end{prop}

\begin{proof}
We need to prove that $\psi_\lambda^{(j)}|_{\Gal_{K_v}}$ has distinct Hodge-Tate numbers for any $v\in S_\ell$
and any embedding $K_v\hto\overline E_\lambda$.
Let $\sigma_\lambda:\Gal_K\to\GL(U_\lambda)$ be an irreducible summand of $\rho_\lambda$ 
and $\bG_{\sigma_\lambda}$ be its algebraic monodromy group.
Since the irreducible $\sigma_\lambda$ is of type $A$ by Corollary \ref{corprop1},
there is a natural morphism given by tensor decomposition of $(\bG_{\sigma_\lambda}^{\der}, U_\lambda)$:
\begin{equation}\label{morp1}
\prod_{k\in \Delta_\lambda}\SL_{k+1,\overline E_\lambda}  \to\bG_{\sigma_\lambda}^{\der}\subset\GL_{U_\lambda},
\end{equation}
where $\Delta_\lambda$ is the multiset of integers corresponding to the simple factors $A_k$ of $\bG_{\sigma_\lambda}^{\der}$.

Since every irreducible representation of $\SL_{k+1,\overline E_\lambda}$ can be extended to $\GL_{k+1,\overline E_\lambda}$
and $\bG_{\sigma_\lambda}$ contains the homothety $\mathbb{G}_m$ by assumption,
the morphism \eqref{morp1}  is extended to 
$$\pi_\lambda: \mathbb{G}_m\times (\prod_{k\in \Delta_\lambda}\GL_{k+1,\overline E_\lambda})  \to\bG_{\sigma_\lambda}\subset\GL_{U_\lambda},$$
such that $\pi_\lambda$ is identity on $\mathbb{G}_m$ and the image of $\pi_\lambda$ is $\bG_{\sigma_\lambda}$.
Then the kernel of $\pi_\lambda$ is a central torus by construction. 
Hence, $\sigma_\lambda|_{\Gal_{K_v}}$ admits a Hodge-Tate lift  
$$\widetilde\sigma_\lambda: \Gal_{K_v} \to \overline E_\lambda^\times\times \prod_{k\in \Delta_\lambda}\GL_{k+1}(\overline E_\lambda)$$
by \cite[Corollary 3.2.12]{Pat19}. By the construction of $\pi_\lambda$, 
the regularity of $\sigma_\lambda$ (as $\rho_\lambda$ is regular), 
and \cite[Lemmas 2.2.4 and 2.2.6]{Pat19},
every component of $\widetilde\sigma_\lambda$ has distinct Hodge-Tate numbers with respect to 
any $K_v\hto\overline E_\lambda$. Whenever $k=1$, this assertion is also true for the 
three dimensional representation 
$$\Gal_{K_v} \to \GL_{2}(\overline E_\lambda)\to\PGL_2(\overline E_\lambda)\subset\GL_3(\overline E_\lambda)$$
given by the (trace zero) adjoint representation of $\GL_{2,\overline E_\lambda}$.
Since $\psi_\lambda^{(j)}|_{\Gal_{K_v}}$ is also given this way by some irreducible $\sigma_\lambda$ and some $k=1$,
we are done.
\end{proof}

We may assume $\{\rho_\lambda\}$ is $\GL_n(E_\lambda)$-valued by \cite[Theorem 1.3]{BH26} and extending coefficients.
Since $\{\rho_\lambda\otimes\rho_\lambda^\vee\}$ is a $\GL_n(E_\lambda)$-valued strictly compatible system of 
the totally real field $K$ and
$$\bigoplus_{1\leq j\leq t}\psi_\lambda^{(j)}:\Gal_K\to \prod_{1\leq j\leq t}\SO_3(\overline E_\lambda)\subset\GL_{3t}(\overline E_\lambda)$$
is a subrepresentation of $(\rho_\lambda\otimes\rho_\lambda^\vee)\otimes \overline E_\lambda$ for every $\lambda$,
there exist $\lambda_1\in\Sigma_E$ and a (potentially automorphic) strictly compatible system
\begin{equation}\label{adsys}
\{\phi_\lambda^{(j)}:\Gal_K\to\GL_3(\overline E_\lambda)\}~\text{for all}~1\leq j\leq t
\end{equation}
(extending coefficients if necessary) such that $\phi_{\lambda_1}^{(j)}=\psi_{\lambda_1}^{(j)}$ for all $1\leq j\leq t$ by Proposition \ref{prop_SO3 potential automorphy}.

\begin{defi}
Define the strictly compatible system $\{\phi_\lambda:=\bigoplus_{1\leq j\leq t}\phi_\lambda^{(j)}\}$.
\end{defi}

\begin{prop}\label{SO3t}
For all $\lambda$, the algebraic monodromy group $\bG_{\phi_\lambda}$ of $\phi_\lambda$ is the subgroup
$$\prod_{1\leq j\leq t}\SO_{3,\overline E_\lambda}\subset \prod_{1\leq j\leq t}\GL_{3,\overline E_\lambda}.$$
\end{prop}

\begin{proof}
Since the assertion is true when $\lambda=\lambda_1$, Theorem \ref{Serre-Hui} implies that 
$\bG_{\phi_\lambda}$ is a connect and rank $t$ semisimple group for all $\lambda$.
Since \eqref{adsys} is potentially automorphic for all $j$, $\bG_{\phi_\lambda}$ is contained in 
$\prod_{1\leq j\leq t}\GO_{3,\overline E_\lambda}$ for all $\lambda$.
We are done.
\end{proof}

Consider the $(n+3t)$-dimensional semisimple compatible system given by direct sum
$$\{\rho_\lambda\oplus \phi_\lambda:\Gal_K\to \GL_n(\overline E_\lambda)\times\GL_{3t}(\overline E_\lambda)\}$$
with algebraic monodromy groups $\{\hat\bG_\lambda\subset\GL_{n,\overline E_\lambda}\times\GL_{3t,\overline E_\lambda}\}$. 
Denote by $\pi_1$ and $\pi_2$ the projection of $\GL_n\times \GL_{3t}$
to the first and second factor. Then $\pi_1(\hat\bG_\lambda)=\bG_\lambda$ and $\pi_2(\hat\bG_\lambda)=\bG_{\phi_\lambda}$.

\begin{prop}\label{eqadjoint}
For all $\lambda$, the first projection $\pi_1:\hat\bG_{\lambda}\to\bG_{\lambda}$ is an isomorphism
and the morphism 
$$\beta_\lambda: \bG_\lambda\stackrel{\pi_1^{-1}}{\longrightarrow}\hat\bG_{\lambda}\stackrel{\pi_2}{\longrightarrow}\bG_{\phi_\lambda}\subset \GL_{3t,\overline E_\lambda}$$
is equivalent to the adjoint action on the subspace $A_1^t\subset \mathrm{Lie}(\bG_\lambda)$.
In particular, the representations $\phi_\lambda$ and $\bigoplus_{1\leq j\leq t}\psi_\lambda^{(j)}$ are equivalent.
\end{prop}

\begin{proof}
By construction, the assertions hold for $\lambda=\lambda_1$. 
Then \cite[Corollary 3.13]{HL26} implies that $\pi_1:\hat\bG_{\lambda_1}\to\bG_{\lambda_1}$ is an isomorphism for all $\lambda$,
so that $\beta_\lambda$ is well-defined for all $\lambda$.
Since the image of $\beta_\lambda$ is $\prod_{1\leq j\leq t}\SO_{3,\overline E_\lambda}$ (Proposition  \ref{SO3t}),
the representation
$\beta_\lambda$ can only be the adjoint action on the subspace $A_1^t\subset \mathrm{Lie}(\bG_\lambda)$ (Corollary \ref{corprop1}).
The last assertion also follows since $\phi_\lambda=\beta_\lambda\circ\rho_\lambda$.
\end{proof}

\begin{cor}\label{finish}
The root systems $\Phi_{\bG_1}$ and $\Phi_{\bH_1}$ coincide.
\end{cor}

\begin{proof}
Consider the connected semisimple subgroups $\hat\bG_{\lambda_0,\C}^{\der}$ and $\hat\bG_{\lambda,\C}^{\der}$ in $\GL_{n,\C}\times\GL_{3t,\C}$.
By \cite[Theorem 3.12(ii)]{HL26} and up to conjugation,
we let $\hat\bT\subset \GL_{n,\C}\times\GL_{3t,\C}$ be a common maximal torus of the two groups.
Without loss of generality, assume $\pi_1(\hat\bT)=\bT$.
Since $\pi_1:\hat\bT\to\bT$ is an isomorphism and the pull-back $\pi_1^*(\Phi_{\bG_1})$ (resp. $\pi_1^*(\Phi_{\bH_1})$)
coincides with the weights of $\hat\bT\to\GL_{3t,\C}$ by Proposition \ref{eqadjoint},
we have $\Phi_{\bG_1}=\Phi_{\bH_1}$.
\end{proof}

\section*{Acknowledgments}
We thank Gemini for its computational assistance in determining the weights of the irreducible representations of $\SO_{6,\C}$ and for generating the figures.


\begin{thebibliography}{}


\bibitem[BLGGT14]{BLGGT14}
Thomas Barnet-Lamb, Toby Gee, David Geraghty, and Richard Taylor:
Potential automorphy and change of weight, \textit{Ann. of Math.} {\bf 179} (2014), no. 2, 501--609.

\bibitem[BH26]{BH26}
Gebhard B\"ockle and  Chun-Yin Hui:
On coefficients, potentially abelian quotients, and residual irreducibility of compatible systems, preprint, 
arXiv:2602.16452.

\bibitem[BdS49]{BdS49}
Armand Borel and Jean de-Siebenthal: 
Les sous-groupes ferm\'es de rang
maximum des groupes de Lie clos, \textit{Commentarii mathematici Helvetici} \textbf{23}
(1949): 200--221.

\bibitem[CG13]{CG13}
Frank Calegari and Toby  Gee: 
Irreducibility of automorphic Galois representations of $\GL(n)$, $n$ at most $5$, 
\textit{Annales de l'Institut Fourier} \textbf{63}(5), p. 1881--1912, 2013.


\bibitem[De74]{De74} 
  Pierre Deligne: 
  La conjecture de Weil I, 
  \textit{Publ. Math. I.H.E.S.}, \textbf{43} (1974), 273-307.

\bibitem[Fa83]{Fa83}
  Gerd Faltings:
  Endlichkeitss$\ddot{\mathrm{a}}$tze f$\ddot{\mathrm{u}}$r abelsche Variet$\ddot{\mathrm{a}}$ten $\ddot{\mathrm{u}}$ber Zahlk$\ddot{\mathrm{o}}$rpern. 
  \textit{Inventiones Mathematicae} \textbf{73} (1983), 
  no.\ 3, 349--366.

\bibitem[FW84]{FW84} 
  Gerd Faltings and Gisbert W\"ustholz  (eds.):
  Rational Points, Seminar Bonn/Wuppertal 1983-1984, Vieweg 1984.
	
\bibitem[FH91]{FH91}
William Fulton and Joe Harris: 
Representation theory, A first course, Grad. Texts in Math., 129 Read. Math. Springer-Verlag (1991).

\bibitem[GOV94]{GOV94}
V.V. Gorbatsevich, A.L. Onishchik, and E.B. Vinberg: 
Lie Groups and Lie Algebras III, English transl. in Encycl. Math Sc. 41, Springer-Verlag, Berlin, Heidelberg, 1994.

\bibitem[HLTT16]{HLTT16}
Michael Harris, Kai-Wen Lan, Richard Taylor, and Jack Thorne:
On the rigid cohomology of certain Shimura varieties, \textit{Res. Math. Sci.} \textbf{3} (2016), article no. 37, 308 pp.

\bibitem[How92]{How92}
Roger Howe: 
Perspectives on invariant theory: Schur duality, multiplicity-free actions and beyond, in: Ilya Piatetski-Shapiro and Stephen Gelbart (Eds), The Schur lectures (1992) (Tel Aviv), Israel Math. Conf. Proc., 8 Bar-Ilan University, Gelbart Research Institute for Mathematical Sciences, Ramat Gan; distributed by the American Mathematical Society, Providence, RI, 1995, pp. 1-182.

\bibitem[Hui12]{Hui12}
 Chun-Yin Hui:
Specialization of monodromy group and $l$-independence, 
\textit{C. R. Acad. Sci. Paris}, Ser. I, \textbf{350} (2012), p. 5--7.


\bibitem[Hui13]{Hui13}
 Chun-Yin Hui:
Monodromy of Galois representations and equal-rank subalgebra equivalence, \textit{Math. Res. Lett.} {\bf 20} (2013), no. 4, 705--728.



\bibitem[Hui18]{Hui18}
 Chun-Yin Hui:
On the rationality of certain type $A$ Galois representations, \textit{Trans. Amer. Math. Soc.} {\bf 370} (2018), no. 9, 6771--6794.

\bibitem[Hui23a]{Hui23a}
 Chun-Yin Hui:
Monodromy of subrepresentations and irreducibility of low degree automorphic Galois representations, 
\textit{J. Lond. Math. Soc.} (2) {\bf 108} (2023), no. 6, 2436--2490.

\bibitem[Hui23b]{Hui23b}
 Chun-Yin Hui:
Monodromy of four-dimensional irreducible compatible systems of $\mathbb Q$, \textit{Bull. Lond. Math. Soc.} {\bf 55} (2023), no. 4, 1773--1790.

\bibitem[Hui25]{Hui25}
 Chun-Yin Hui:
On the rationality of algebraic monodromy groups of compatible systems, 
\textit{Journal of the European Mathematical Society}, \textbf{27} (2025), no. 8, pp. 3447--3495.

\bibitem[HL16]{HL16}
Chun Yin Hui and Michael Larsen:
Type A images of Galois representations and maximality, 
\textit{Mathematische Zeitschrift} \textbf{284} (2016), no. 3-4, p. 989--1003.

\bibitem[HL20]{HL20}
Chun Yin Hui and Michael Larsen:
Maximality of Galois actions for abelian and hyper-Kahler varieties, 
\textit{Duke Mathematical Journal} \textbf{169} (2020), no. 6, 1163--1207.


\bibitem[HL24]{HL24}
 Chun-Yin Hui and Wonwoong Lee:
Monodromy and irreducibility of type $A_1$ automorphic Galois representations, arXiv:2407.12566,
accepted by \textit{Indiana University Mathematics Journal}.

\bibitem[HL26]{HL26}
 Chun-Yin Hui and Wonwoong Lee:
 Rectangular representations and $\lambda$-independence of algebraic monodromy groups, 
\textit{International Mathematics Research Notices}, Volume 2026, Issue 8, April 2026, rnag071, https://doi.org/10.1093/imrn/rnag071

\bibitem[LP90]{LP90} 
 Michael Larsen and Richard Pink: 
	Determining representations from invariant dimensions, \textit{Invent. Math.} \textbf{102},
377-398 (1990).

\bibitem[LP92]{LP92}
 Michael Larsen and Richard Pink: 
On $\ell$-independence of algebraic monodromy groups in compatible systems of representations, \textit{Invent. Math.} {\bf 107} (1992), no. 3, 603--636.

\bibitem[LP95]{LP95}
 Michael Larsen and Richard Pink: 
Abelian varieties, l-adic representations, and l-independence, \textit{Math. Ann.} \textbf{302} (1995), no. 3, 561-579. 

\bibitem[Mo17]{Mo17}
   Ben Moonen:
		Families of Motives and the Mumford-Tate Conjecture,
		\textsl{Milan J. of Math.} \textbf{85} (2017), 257-307.

\bibitem[Mum66]{Mum66}
David Mumford:
 Families of abelian varieties. In: Algebraic Groups and Discontinuous
Subgroups, Proc. Sympos. Pure Math., Boulder, Colo., 1965, pp.
347--351, Amer. Math. Soc., Providence, R.I., 1966.


\bibitem[Pat19]{Pat19}
Stefan Patrikis: Variations on a theorem of Tate, \textit{Mem. Amer. Math. Soc.} {\bf 258} (2019), no. 1238, viii+156 pp.

\bibitem[PT15]{PT15}
 Stefan Patrikis and Richard Taylor:
	Automorphy and irreducibility of some $l$-adic representations, \textit{Compos. Math.} 
	\textbf{151} (2015), 207--229.
	
\bibitem[Pi98]{Pi98}
Richard Pink:
$\ell$-adic algebraic monodromy groups, cocharacters, and the Mumford-Tate conjecture.
\textit{J. Reine Angew. Math}. \textbf{495}, 187--237 (1998).

\bibitem[Ram08]{Ram08}
  Dinakar Ramakrishnan:
	Irreducibility and cuspidality. Representation theory and automorphic forms, 1--27, 
	Progr. Math., 255, Birkh$\mathrm{\ddot{a}}$user Boston, Boston, MA, (2008).
	
\bibitem[Sc15]{Sc15}
  Peter Scholze:
	On torsion in the cohomology of locally symmetric varieties, \textit{Ann. of Math.} (2), 
	\textbf{182} (2015), no. 3, 945--1066.
	
	
\bibitem[Ser81]{Ser81}
Jean-Pierre Serre:	
Lettre \'{a} Ken Ribet du 1/1/1981 et du 29/1/1981, (Oeuvres IV, no. 133).

\bibitem[Ser94]{Ser94}
Jean-Pierre Serre:	
	Propri\'et\'es conjecturales des groupes de Galois motiviques et des repr\'esentations $l$-adiques. Motives (Seattle, WA, 1991), 377--400, Proc. Sympos. Pure Math., 55, Part 1, Amer. Math. Soc., Providence, RI, 1994. 
	
\bibitem[Ser98]{Ser98} 
Jean-Pierre Serre:	
Abelian $l$-adic representation and elliptic curves, Research Notes in Mathematics Vol. 7 (2nd ed.), \textit{A K Peters} (1998).


\bibitem[Yu16]{Yu16}
Jun Yu: On the dimension datum of a subgroup, \textit{Duke Math. J.} \textbf{165} (2016), no. 14,
2683-2736.

\bibitem[Za79]{Za79}
Yu. G. Zarhin: 
Abelian varieties, $\ell$-adic representations and Lie algebras. Rank independence on $\ell$, 
\textit{Invent. Math.} \textbf{55} (1979) 165-176.

\bibitem[Za85]{Za85}
Yu. G. Zarhin: 
Weights of simple Lie algebras in the cohomology of algebraic varieties,
\textit{ Math. USSR-Izv.} 24 (1985), no. 2, 245--281.



\bibitem[Za92]{Za92}
Yu. G. Zarhin:
Abelian varieties having a reduction of K3 type, \textit{Duke Math. J.} \textbf{65} (1992), 511-527.

\end{thebibliography}
\end{document}